\documentclass[11pt,paper=a4,DIV=12,abstract=true]{scrartcl}

\usepackage[T1]{fontenc}
\usepackage[utf8]{inputenc}
\usepackage{lmodern}
\usepackage{microtype}

\usepackage{amsmath,amssymb,amsthm,mathtools}
\usepackage{bm,dsfont,comment}
\usepackage[english]{babel}
\usepackage[shortlabels]{enumitem}
\DeclareUnicodeCharacter{00A0}{ }

\usepackage{graphicx}
\usepackage{booktabs}
\usepackage{threeparttable}
\usepackage{authblk}

\usepackage{aliascnt}
\usepackage[dvipsnames]{xcolor}

\usepackage[round,authoryear]{natbib}
\usepackage[unicode=true]{hyperref}
\usepackage[nameinlink,noabbrev,capitalize]{cleveref}
\setkomafont{disposition}{\normalfont\bfseries}
\addtokomafont{section}{\large}
\addtokomafont{subsection}{\normalsize}
\setkomafont{title}{\normalfont\bfseries}
\newcommand{\manuscripttitle}[1]{\title{{\Large #1}}}
\setkomafont{author}{\normalfont}
\setkomafont{date}{\normalfont}
\setkomafont{caption}{\small}
\setkomafont{captionlabel}{\small\bfseries}

\numberwithin{equation}{section}

\theoremstyle{plain}
\newtheorem{theorem}{Theorem}[section]

\newaliascnt{proposition}{theorem}
\newtheorem{proposition}[proposition]{Proposition}
\aliascntresetthe{proposition}

\newaliascnt{lemma}{theorem}
\newtheorem{lemma}[lemma]{Lemma}
\aliascntresetthe{lemma}

\newaliascnt{corollary}{theorem}
\newtheorem{corollary}[corollary]{Corollary}
\aliascntresetthe{corollary}

\theoremstyle{definition}

\newaliascnt{assumption}{theorem}

\aliascntresetthe{assumption}

\newaliascnt{definition}{theorem}
\newtheorem{definition}[definition]{Definition}
\aliascntresetthe{definition}

\newaliascnt{example}{theorem}
\newtheorem{example}[example]{Example}
\aliascntresetthe{example}

\theoremstyle{remark}

\newaliascnt{remark}{theorem}

\aliascntresetthe{remark}

\crefname{theorem}{Theorem}{Theorems}
\Crefname{theorem}{Theorem}{Theorems}
\crefname{proposition}{Proposition}{Propositions}
\Crefname{proposition}{Proposition}{Propositions}
\crefname{lemma}{Lemma}{Lemmas}
\Crefname{lemma}{Lemma}{Lemmas}
\crefname{corollary}{Corollary}{Corollaries}
\Crefname{corollary}{Corollary}{Corollaries}
\crefname{assumption}{Assumption}{Assumptions}
\Crefname{assumption}{Assumption}{Assumptions}
\crefname{definition}{Definition}{Definitions}
\Crefname{definition}{Definition}{Definitions}
\crefname{example}{Example}{Examples}
\Crefname{example}{Example}{Examples}
\crefname{remark}{Remark}{Remarks}
\Crefname{remark}{Remark}{Remarks}

\newcommand{\re}{\mathbb{R}}
\newcommand{\replus}{\re_{+}}

\newcommand{\PP}{\mathbb{P}}

\newcommand{\from}{{:}\penalty\binoppenalty\mskip\thickmuskip}

\makeatletter

\newcommand{\makeoverbar}[7]{%
  \setbox0=\hbox{$\m@th#2\mkern#5mu{{}#3{}}\mkern#6mu$}%
  \setbox1=\null \dimen@=#4\fontdimen8#13 \dimen@=3.5\dimen@
  \advance\dimen@ by \ht0 \dimen@=-#7\dimen@ \advance\dimen@ by \wd0
  \ht1=\ht0 \dp1=\dp0 \wd1=\dimen@
  \dimen@=\fontdimen8#13 \fontdimen8#13=#4\fontdimen8#13
  \rlap{\hbox to \wd0{$\m@th\hss#2{\overline{\box1}}\mkern#5mu$}}
  \fontdimen8#13=\dimen@}
\makeatother

\allowdisplaybreaks
\newcommand{\keywords}[1]{\par\medskip\noindent\textbf{Keywords.} #1}
\newcommand{\msc}[1]{\par\smallskip\noindent\textbf{MSC 2020.} #1}
\newcommand{\jel}[1]{\par\smallskip\noindent\textbf{JEL classification.} #1}

\hypersetup{%
  hidelinks,
  pdftitle={{\'E}mery Generative Adversarial Networks},
  pdfauthor={Aleksandar Arandjelovi\'{c}},
  pdfkeywords={{\'E}mery topology; semimartingales; stochastic integration; best approximation; initial enlargement of filtrations; disintegration; neural networks; generative adversarial networks.}
}

\manuscripttitle{{\'E}mery Generative Adversarial Networks}

\author{Aleksandar Arandjelovi\'{c}}
\affil{Institute for Statistics and Mathematics\\
Vienna University of Economics and Business\\
\texttt{aleksandar.arandjelovic@wu.ac.at}}

\date{December 28, 2026}

\begin{document}

\maketitle 

\begin{abstract}
We develop a generative adversarial framework for approximating semimartingales in the \'Emery topology using parametrized families of generators and discriminators defined in terms of neural networks.
To characterize the resulting optimization problem, we construct two families of metrics inducing the \'Emery topology, one of which is based solely on terminal values of stochastic integrals.
We show that the supremum defining each metric may be taken over the same countable family of elementary predictable discriminators with coefficients represented by feedforward neural networks.
For any driving semimartingale, we use such networks to construct a dense sequence of generators in the corresponding space of stochastic integrals.
Under additional assumptions on the driving semimartingale, we identify a linear projection onto this space that is simultaneously optimal for all the metrics considered and characterize the irreducible approximation error via the total variation of the difference between a semimartingale and its projection.
Furthermore, we derive disintegration formulas expressing distances and optimal approximation errors under initial enlargement of the filtration as averages of their conditional counterparts.
Numerical experiments with a stochastic volatility model illustrate how the approximation error depends on the information available to the generators and on the underlying filtration.
\end{abstract}

\msc{Primary 60G48, 60H05; Secondary 60G07, 68T07.}
\jel{C02, C45, C63.}

\clearpage

\section{Introduction}\label{sec:introduction}
Generative modeling concerns the construction of synthetic observations and paths whose statistical and dynamic properties resemble those of observed data or a stochastic model.
In probabilistic terms, one specifies a parametric family $(X^\theta)_{\theta\in\Theta}$ of random variables or stochastic processes, generated from a ``simple'' source of randomness such as a Gaussian variable or a Brownian motion.
Given a target $X$, the parameter $\theta$ is then chosen so that $X^\theta$ approximates $X$ with respect to a prescribed distance or error.
Depending on the application, approximation may be required to preserve different features of $X$, ranging from its marginal distributions and temporal dependence to the flow of information and the structural properties of a stochastic process.
Two basic questions then arise: whether the family $(X^\theta)_{\theta\in\Theta}$ is sufficiently rich to approximate $X$, and whether the chosen distance captures the properties of $X$ that one wishes to preserve.

Earlier statistical work considered generative models specified implicitly by a stochastic mechanism from which observations can be generated \citep{diggle84inference}.
In such models, greater flexibility in the family $(X^\theta)_{\theta\in\Theta}$ can be obtained through nonlinear transformations of the source of randomness.
Neural networks have become particularly useful for this purpose because they provide a parametrized class of nonlinear functions with strong approximation properties \citep{cybenko89approximation,hornik91approximation}, while their parameters are amenable to optimization by stochastic approximation methods \citep{robbins51stochastic,kiefer52stochastic}.
Using neural networks to parametrize nonlinear transformations yields flexible generative models without requiring the induced probability distribution or its likelihood to admit an explicit or otherwise tractable form.
The parameter $\theta$ may then be chosen by minimizing a loss, estimated from samples of $X^\theta$ and $X$, that measures the approximation error.

Generative adversarial networks (GANs), introduced by \citet{goodfellow14generative}, define such a loss using two neural networks: a generator mapping the source of randomness to $X^\theta$, and a discriminator $H$ evaluated at $X$ and $X^\theta$.
The discriminator is chosen to maximize $\mathbb E[\log H(X)]+\mathbb E[\log(1-H(X^\theta))]$ over a class of neural networks $\mathcal H$, while the generator is chosen to minimize the same expression over $\theta\in\Theta$.
Two important variants of this two-player minimax problem are $f$-GANs and Wasserstein GANs, which differ in how $X^\theta$ is compared with $X$.
The family of $f$-GANs \citep{nowozin16variational} extends the variational representation of $f$-divergences used for statistical estimation by \citet{nguyen10estimating} to adversarial training of generative models.
If $f^\ast$ denotes the Legendre--Fenchel conjugate of $f$, the discriminator is chosen to maximize $\mathbb E[H(X)]-\mathbb E[f^\ast(H(X^\theta))]$, with $H$ taking values in $\operatorname{dom}f^\ast$.
The original logarithmic GAN objective can be recovered, up to an affine transformation, from the variational representation of the Jensen--Shannon divergence.
An alternative approach uses integral probability metrics (IPMs, \citet{muller97integral}), among which total variation is, up to a multiplicative constant, the only non-trivial example that is also an $f$-divergence \citep[Theorem~A.1]{sriperumbudur12empirical}.
IPMs are of the form
\begin{equation}\label{eq:ipm}
\sup_{H\in\mathcal H}\bigl|\mathbb E[H(X)-H(X^\theta)]\bigr|,
\end{equation}
where $\mathcal H$ denotes a class of test functions.
Motivated by the fact that, on a compact metric space, the topology induced by the Wasserstein distance $W_1$ of order one is weaker than that induced by the Jensen--Shannon divergence, \citet{arjovsky17wasserstein} introduced Wasserstein GANs to improve the stability of the optimization problem and reduce mode collapse, whereby $X^\theta$ reproduces only part of the variability of $X$.
By Kantorovich--Rubinstein duality \citep[Particular Case~5.16]{villani09optimal}, $W_1$ is the IPM generated by the class of real-valued $1$-Lipschitz functions on the state space of $X$.

In mathematical finance, insider information is commonly modeled by an enlargement of the market filtration.
Such an enlargement need not preserve the semimartingale property of asset price processes and, even when it does, may alter their semimartingale decomposition.
\citet{jacod85grossissement} established a sufficient condition under which initial enlargement of a filtration preserves the semimartingale property.
\citet{jeulin78grossissement} showed that a local martingale may acquire a nontrivial drift under progressive enlargement of the filtration.
\citet{baudoin02conditioned} derived a stochastic differential equation for Brownian motion conditioned to have a prescribed first-passage-time distribution.

Conditioning also arises in generative modeling.
Recent extensions of Kantorovich--Rubinstein duality to conditional Wasserstein distances by \citet{chemseddine25conditional} and \citet{arandjelovic26posterior} motivate conditional IPMs of the form
\begin{equation}\label{eq:conditional-ipm}
\mathbb E\Bigl[\sup_{H\in\mathcal H}\bigl|\mathbb E[H(X)-H(X^\theta)\mid C]\bigr|\Bigr],
\end{equation}
where $C$ denotes a conditioning variable.
Minimizing~\eqref{eq:conditional-ipm} over $\theta$ then corresponds to the approximation of a family of conditional models with a single generator.

Pricing and hedging of contingent claims provide examples in which the choice of generative method depends on the properties of the stochastic process one wishes to preserve.
For example, \citet{brunick13mimicking} showed that an Itô process can be mimicked by a weak solution of an SDE with state-dependent coefficients on an augmented state space, preserving, at each time, the joint distribution of the process and certain path functionals, such as its running average or maximum.
\citet{wiese20quant} instead used GANs with temporal convolutional networks to generate financial time series, while \citet{liao24signature} used conditional expected signatures to approximate the distribution of future observations given past observations.
Alternatively, one may parametrize the coefficients of stochastic differential equations, as done by \citet{kidger21neural} and \citet{gierjatowicz22robust} using neural networks and by \citet{cuchiero25universal} using signatures of Lévy processes.
The role of risk measures in fitting generative models is illustrated by \citet{cont26tail}, who used the joint elicitability of Value-at-Risk and Expected Shortfall \citep[Corollary~5.5]{fissler16higher} to train a GAN using portfolio losses from static and dynamic trading strategies.

When generative models are used for optimal stopping or hedging, the distinction between static and dynamic trading is relevant to the choice of distance.
Stopping times and trading strategies generally depend on the underlying filtration, whereas the Wasserstein distance permits couplings under which the past of one process may reveal additional information about the future of the other.
To exclude such anticipative couplings, one may instead consider an adapted Wasserstein distance, in which the admissible couplings are restricted to account for the filtrations of the two processes.
In the case of natural filtrations, a coupling $\mathcal L(Y,Z)$ of $\mathcal L(X)$ and $\mathcal L(X^\theta)$ is causal from $Z$ to $Y$ if
\begin{equation*}
\mathcal L(Y_{\leq t}\mid Z)=\mathcal L(Y_{\leq t}\mid Z_{\leq t}),\qquad t\in[0,1],
\end{equation*}
and bicausal if it is causal in both directions.
Thus, under a bicausal coupling, the conditional distribution of either process up to time $t$, given the entire path of the other, depends only on the latter up to time $t$.
The bicausality condition underlies the distance developed by \citet{pflug12distance} in discrete time for stochastic optimization with nonanticipative decisions made over several periods.
In continuous time, \citet{acciaio20causal} applied causal transport to optimal stopping and utility maximization, while \citet{backhoffveraguas20adapted} defined an adapted Wasserstein distance for continuous semimartingales using couplings that are bicausal with respect to the right-continuous versions of the natural filtrations.
Causal transport has also been used in generative modeling, where \citet{xu20causal} introduced COT-GAN with a loss based on causal optimal transport, while \citet{acciaio26variational} obtained an upper bound on the causal Wasserstein distance in terms of the loss of a variational autoencoder.

The adapted Wasserstein distance of \citet{backhoffveraguas20adapted} depends only on the distributions of the two processes on canonical path space.
Adapted Wasserstein distances have also been developed for processes equipped with general filtrations \citep{bartl25wasserstein}.
In either setting, one optimizes over couplings of the two processes.
Alternatively, one may wish to approximate a semimartingale on a given filtered probability space.
This distinction is reminiscent of that between weak and strong solutions of stochastic differential equations driven by semimartingales \citep[see][Definition~1.2 and the preceding paragraph]{kurtz14weak}.

To illustrate the difference between the two approaches, we adapt an example of \citet[Example~5.1]{backhoffveraguas25adapted}.
Let $C$ be a Rademacher random variable on a complete probability space and consider the constant filtration generated by $C$ and the null sets.
For $\varepsilon\in[0,1]$, let $S^\varepsilon$ be the process obtained by linear interpolation between $S_0^\varepsilon=0$, $S_{1/2}^\varepsilon=\varepsilon C$ and $S_1^\varepsilon=C$, and set $S=S^0$.
Since the processes $S^\varepsilon$ are adapted and have continuous paths of finite variation, they are semimartingales.
By symmetry, $\mathcal L(S) = \mathcal L(-S)$, and hence the processes $S$ and $-S$ have zero adapted Wasserstein distance in the sense of \citet{backhoffveraguas20adapted}, although their terminal values differ almost surely.
Moreover, $S^\varepsilon$ converges uniformly in $L^1$ to $S$ as $\varepsilon\searrow0$, whereas
\begin{equation*}
\mathcal{AW}_1\bigl(\mathcal L(S),\mathcal L(S^\varepsilon)\bigr)=1+\varepsilon,\qquad \varepsilon\in(0,1],
\end{equation*}
where $\mathcal{AW}_1$ denotes the adapted Wasserstein distance of order~$1$ between distributions of continuous semimartingales \citep[Definition~1.3]{backhoffveraguas20adapted}.
See Example~\ref{ex:aw-emery} below for further details.

This example shows that a distance between distributions on path space cannot, in general, characterize convergence of semimartingales on a given filtered probability space.
By contrast, the \'Emery metric, which induces the semimartingale topology, is defined directly in terms of the semimartingales $X$ and $X^\theta$:
\begin{equation}\label{eq:emery_intro}
d_{\mathrm E}(X,X^\theta)=\sup_{H\in\mathcal E_1}\mathbb E\Bigl[1\wedge\sup_{t\in[0,1]}\bigl|(H\cdot(X-X^\theta))_t\bigr|\Bigr],
\end{equation}
where $\mathcal E_1$ denotes the class of elementary predictable processes uniformly bounded by one.
In the example above, we have $d_{\mathrm E}(S,-S)=1$, whereas $d_{\mathrm E}(S,S^\varepsilon)\to0$ as $\varepsilon\searrow0$.
The semimartingale topology originates in the work of \citet{emery79topologie}, which was motivated by the stability of solutions to stochastic differential equations.
It was subsequently developed by \citet{memin80espaces} and \citet{stricker81remarques} in the theory of stochastic integration, before being used by \citet{delbaen94general} in the proof of the fundamental theorem of asset pricing.
In analogy with \eqref{eq:ipm}, the supremum in \eqref{eq:emery_intro} suggests using elementary predictable processes as discriminators and representing their coefficients by neural networks.
Moreover, when the filtration is generated by a L\'evy process, \citet[Theorem~4.5]{arandjelovic26algorithmic} proved that every stochastic integral can be approximated in the semimartingale topology by integrals of elementary predictable processes whose coefficients are represented by neural networks.

Motivated by the preceding discussion, we propose to approximate semimartingales in the \'Emery topology using parametrized families of generators and discriminators defined in terms of neural networks.
Our contributions are as follows.
\begin{enumerate}[label=\Roman*.]
\item We introduce \'Emery generative adversarial networks (\'Emery GANs), in which the generators are constructed by stochastic integration with respect to a driving semimartingale and both the integrands and discriminators are elementary predictable processes whose coefficients are represented by neural networks.
\item We construct two families of metrics inducing the \'Emery topology, one based solely on terminal values of stochastic integrals (Proposition~\ref{prop:equivalent-emery-metrics}), and show that a single sequence of elementary predictable discriminators with coefficients represented by neural networks suffices to represent all these metrics (Theorem~\ref{thm:countable-representation}).
\item We show that a single sequence of initial values and integrands with coefficients represented by neural networks yields a dense family of generators in the space of stochastic integrals with respect to any driving semimartingale (Theorem~\ref{thm:density-best-approximation}).
Under additional assumptions on the driving semimartingale, we identify a canonical linear projection onto the corresponding space of stochastic integrals that is optimal for all the metrics considered and characterize the irreducible approximation error in terms of the total variation of the singular component $R^X$ (Proposition~\ref{prop:density-best-approximation}).
\item We extend the approximation problem to the conditional setting and establish a disintegration principle under initial enlargement of the filtration.
Specifically, for each of the metrics introduced above, the distance between two semimartingales with respect to the enlarged filtration coincides with the average of its conditional counterparts (Theorem~\ref{thm:disintegration}).
\item In numerical experiments with a stochastic volatility model, we investigate how the approximation error varies with the information on which the generator coefficients depend and how it is affected by initial enlargement of the filtration.
\end{enumerate}

The remainder of the paper is organized as follows.
Section~\ref{sec:problem} formulates the unconditional and conditional approximation problems.
Section~\ref{sec:theoretical-results} proves our main results on representation, approximation and disintegration.
Section~\ref{sec:simulation-study} presents numerical experiments with a stochastic volatility model.
Section~\ref{sec:conclusion} concludes.
Appendix~\ref{sec:auxiliary} contains the proofs of auxiliary results.

\section{Generative modeling and the semimartingale topology}\label{sec:problem}
Let $(\Omega,\mathcal F,\mathbb P)$ be a complete probability space and let $\mathcal N_{\mathbb P}$ denote the collection of all $\mathbb P$-null sets.
For ease of notation, we work on the time interval $[0,1]$, although all results in this section and the next extend to $[0,T]$ for any $T>0$.
Let $E$ be a separable real Banach space and $O=(O_t)_{t\in[0,1]}$ an $E$-valued process such that $O(\omega)$ is right-continuous for every $\omega\in\Omega$.
In order to describe the information available from observations of $O$ over time, we introduce its natural filtration $\mathbb F^0=(\mathcal F_t^0)_{t\in[0,1]}$, defined by $\mathcal F_t^0\coloneqq\sigma(O_s:0\le s\le t)$.
We let $\mathbb F=(\mathcal F_t)_{t\in[0,1]}$ denote the completion of $\mathbb F^0$, i.e. $\mathcal F_t\coloneqq\sigma(\mathcal F_t^0\cup\mathcal N_{\mathbb P})$, assume that $\mathbb F$ is right-continuous, and require all processes to be $\mathbb F$-adapted unless stated otherwise.
Throughout, random variables and stochastic processes are identified up to $\mathbb P$-almost sure equality and indistinguishability, respectively.

Since $O$ has right-continuous paths, a sufficient condition for the right-continuity of $\mathbb F$ when $E$ is finite-dimensional is that $O$ have independent increments, meaning that $O_t-O_s$ is independent of $\mathcal F_s^0$ for all $0\le s<t\le 1$ \citep[Theorem~3]{kruglov10continuity}.
Right-continuity of the filtration also holds for c\`adl\`ag modifications of Feller processes on $\mathbb R^d$, $d\in\mathbb N$ \citep[Theorem~17.3.8 and Remark~17.3.9]{cohen15calculus} and fractional Brownian motion with Hurst parameter in $(0,1)$, whose completed natural filtration coincides with that of an associated Brownian motion \citep[Theorem~11]{picard11representation}.
Moreover, by right-continuity of the paths of $O$, the filtration $\mathbb F$ admits the representation $\mathcal F_t=\sigma(O_s:s\in(\mathbb Q\cap[0,t))\cup\{t\})\vee\sigma(\mathcal N_{\mathbb P})$ for $t\in[0,1]$.

For any $\mathbb R^m$-valued semimartingale $Y$, let $L(Y)$ be the class of predictable processes that are integrable with respect to $Y$ in the sense of \citet[Section~1(d)]{jacod80integrales}.
The stochastic integral of $H \in L(Y)$ with respect to $Y$, defined by $(H\cdot Y)_t=H_0^\top Y_0+\int_{(0,t]}H_s^\top\,\mathrm dY_s$ for $t\in[0,1]$, is typically constructed first for elementary predictable integrands and then extended by approximation to all of $L(Y)$.
A process $H$ is called elementary predictable if there exists $n\in \mathbb N$, deterministic times $0=t_0<\cdots<t_n=1$ and random variables $\eta\in L^\infty(\mathcal F_0)$ and $\xi_i\in L^\infty(\mathcal F_{t_i})$, $i=0,\ldots,n-1$, such that
\begin{equation}\label{eq:elementary}
H_t=\eta\mathbf 1_{\{0\}}(t)+\sum_{i=0}^{n-1}\xi_i\mathbf 1_{(t_i,t_{i+1}]}(t),\qquad t\in[0,1].
\end{equation}
The class of elementary predictable processes, denoted by $\mathcal E$, generates the predictable $\sigma$-field, and $\mathcal E \subset L(X)$ for any semimartingale $X$.
Moreover, $\mathcal E$ is an algebra and a vector lattice, and every bounded left-continuous adapted process is the pointwise limit of a uniformly bounded sequence in $\mathcal E$.
The class $\mathcal E$ also plays a fundamental role in the Bichteler--Dellacherie theorem, which states that an adapted c\`adl\`ag process $X$ is a semimartingale if and only if $(H^n\cdot X)_1\to0$ in probability for every sequence $(H^n)_{n\in\mathbb N}$ in $\mathcal E$ with $\|H^n\|_\infty\to0$.

A classical topology on the space $\mathcal S$ of real-valued c\`adl\`ag $\mathbb F$-semimartingales is the \'Emery topology $\mathcal T_{\mathrm E}$, also called the semimartingale topology.
It is metrizable by the \'Emery metric $d_{\mathrm E}$ introduced in \eqref{eq:emery_intro}, which can be written, for arbitrary $X,Y\in\mathcal S$, as
\begin{equation}\label{eq:emery}
d_{\mathrm E}(X,Y)=\sup_{H\in\mathcal E_1}d_{\mathrm{ucp}}(H\cdot X, H\cdot Y)=\sup_{H\in\mathcal E_1}\mathbb E\bigl[1\wedge(H\cdot(X-Y))_1^*\bigr],
\end{equation}
where $\mathcal E_1$ denotes the class of elementary predictable processes uniformly bounded by one, $U_1^*=\sup_{t\in[0,1]}|U_t|$, and $d_{\mathrm{ucp}}(U,V)\coloneqq\mathbb E[1\wedge(U-V)_1^*]$ is a metric inducing the topology of uniform convergence in probability.
Equivalently, the supremum in $\eqref{eq:emery}$ may be taken over all predictable processes $H$ satisfying $|H|\leq 1$.
The metric $d_{\mathrm E}$ is bounded and translation-invariant, and $\mathcal T_{\mathrm E}$ is strictly finer than the topology of uniform convergence in probability (ucp).
Moreover, $(\mathcal S,\mathcal T_{\mathrm E})$ is a complete topological vector space \citep[Théorème~1]{emery79topologie}, and $d_{\mathrm E}$ is the smallest metric $d\geq d_{\mathrm{ucp}}$ on $\mathcal S$ for which the map $X\mapsto H\cdot X$ is $1$-Lipschitz for every $H\in\mathcal E_1$.
The topology $\mathcal T_{\mathrm E}$ plays a central role in mathematical finance, since convergence of discounted price processes in the \'Emery topology implies convergence of cumulative trading gains in the same topology, uniformly over $H\in\mathcal E_1$ with $H_0=0$.

\begin{example}\label{ex:aw-emery}
We revisit the processes from the introductory example and take $O_t=C$ for $t\in[0,1]$, so that $\mathbb F$ is the constant filtration considered there.
The processes $S$, $-S$ and $S^\varepsilon$ are adapted and have continuous paths of bounded variation, hence they are semimartingales.
By symmetry, $\mathcal L(S)=\mathcal L(-S)$, which implies $\mathcal{AW}_1\bigl(\mathcal L(S),\mathcal L(-S)\bigr)=0$.
By contrast, taking $H\equiv1$ in \eqref{eq:emery} shows that $d_{\mathrm E}(S,-S)\geq\mathbb E[1\wedge|2S_1|]=1$.
Together with $d_{\mathrm E}\leq1$, this yields $d_{\mathrm E}(S,-S)=1$.

Set $Z=S-S^\varepsilon$, and note that $Z$ is of finite variation, so that stochastic integration with respect to $Z$ coincides with pathwise Lebesgue--Stieltjes integration.
Since $Z_0=0$, we thus have
\begin{equation*}
(H\cdot Z)_1^*\leq\int_{(0,1]}|H_s|\,\mathrm dV_s(Z)\leq V_1(Z),\qquad H\in\mathcal E_1.
\end{equation*}
The process $Z$ is obtained by linear interpolation between $0$, $-\varepsilon C$ and $0$ at times $0$, $1/2$ and $1$, respectively.
Hence $Z_1^*=\varepsilon$ and $V_1(Z)=|-\varepsilon C|+|\varepsilon C|=2\varepsilon$.
It follows that $S^\varepsilon\to S$ uniformly in $L^1$ and that $d_{\mathrm E}(S,S^\varepsilon)\leq2\varepsilon\to0$ as $\varepsilon\searrow0$.

To compute the adapted Wasserstein distance, fix $\varepsilon\in(0,1]$ and let $\pi$ be an arbitrary bicausal coupling of $\mathcal L(S)$ and $\mathcal L(S^\varepsilon)$.
On $C([0,1])^2$, define the coordinate processes $X$ and $Y$ by $X_t(x,y)=x(t)$ and $Y_t(x,y)=y(t)$ for $t\in[0,1]$.
Since $X$ vanishes on $[0,1/2]$ and $Y_1=2Y_{1/4}/\varepsilon$ $\pi$-almost surely, causality from $X$ to $Y$ at time $1/4$ yields
\begin{equation*}
\pi(Y_1=1\mid X)=\pi(Y_{1/4}=\varepsilon/2\mid X)=\pi(Y_{1/4}=\varepsilon/2\mid X_{\leq1/2})=\pi(Y_1=1)=1/2
\end{equation*}
$\pi$-almost surely.
In particular, $Y_1$ is independent of $X$ under $\pi$.
Since the two possible paths of $Y$ are uniquely determined by their terminal values, $X$ and $Y$ are independent under $\pi$.
Hence $\pi=\mathcal L(S)\otimes\mathcal L(S^\varepsilon)$ is the unique bicausal coupling.

Under $\pi$, $X$ and $Y$ start at zero and have continuous paths of total variation one.
By continuity, both processes are predictable with respect to any filtration to which they are adapted.
The local martingale parts in their canonical decompositions therefore vanish.
The difference $X-Y$ is obtained by linear interpolation between $0$, $-\varepsilon Y_1$ and $X_1-Y_1$ at times $0$, $1/2$ and $1$, respectively.
Its total variation is therefore $2\varepsilon$ if $X_1=Y_1$ and $2$ otherwise, each of these events having probability $1/2$ under $\pi$.
It follows from \citet[Eq.~(1.4)]{backhoffveraguas20adapted} that
\begin{equation*}
\mathcal{AW}_1\bigl(\mathcal L(S),\mathcal L(S^\varepsilon)\bigr)=\mathbb E_\pi[V_1(X-Y)]=\tfrac12(2\varepsilon+2)=1+\varepsilon.
\end{equation*}
\end{example}

\begin{figure}[!htbp]
\centering
\includegraphics[width=.9\linewidth]{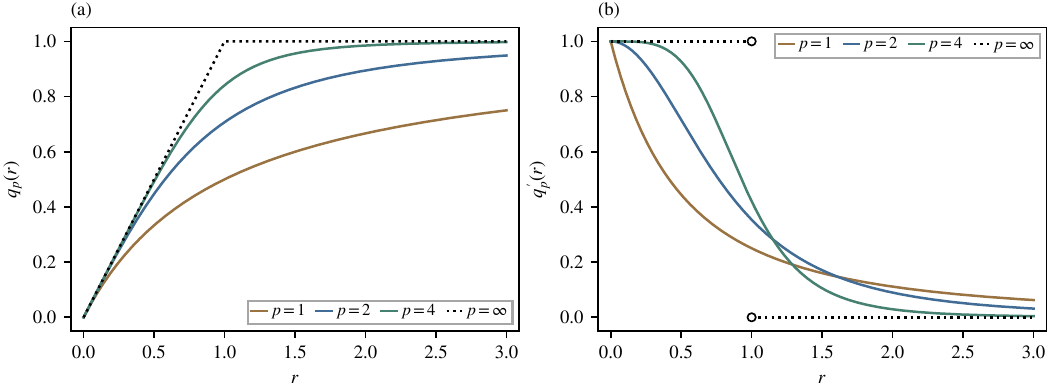}
\caption{The functions $q_p$ (a) and their derivatives (b) for $p\in\{1,2,4,\infty\}$.}
\label{fig:qp}
\end{figure}

The preceding example motivates the use of the \'Emery metric for approximation on a given filtered probability space, but its direct numerical minimization involves the map $r\mapsto1\wedge r$, which has derivative zero for $r>1$, and the path functional $x\mapsto x_1^*$, which is not everywhere differentiable.
To mitigate this issue, we introduce the family $(q_p)_{p\in[1,\infty]}$ defined on $\replus$ by $q_p(r)=r/(1+r^p)^{1/p}$ if $p\in[1,\infty)$, with $q_\infty(r)=1\wedge r$ as the limiting case.
The functions $q_p$ are rescaled versions of the classical power means of negative order \citep[\S\S~2.1--2.3]{hardy52inequalities}.
Unlike $q_\infty$, each $q_p$ with $p\in[1,\infty)$ is continuously differentiable and strictly increasing on $\replus$.
As illustrated in \Cref{fig:qp}, increasing $p$ improves the approximation of $q_\infty$ by $q_p$ but leads to a faster decay of $q_p'(r)$ as $r\to\infty$.
To avoid taking the supremum over time, we also consider $|x_1|$ in place of $x_1^*$.
The fact that the semimartingale topology can equivalently be defined in terms of terminal values of stochastic integrals was established by \citet[Theorem~II.5(a)]{memin80espaces}; see also \citet[Lemma~2.5]{kardaras13closure}.
For indicators of predictable sets, this characterization goes back at least to \citet[Lemma~1.2]{stricker81remarques}.
Based on these observations, we introduce two families of metrics equivalent to $d_{\mathrm E}$.
\begin{proposition}\label{prop:equivalent-emery-metrics}
For $p\in[1,\infty]$ and $X,Y\in\mathcal S$, set
\begin{equation*}
d_{\mathrm E}^{(p)}(X,Y)=\sup_{H\in\mathcal E_1}\mathbb E\bigl[q_p\bigl((H\cdot(X-Y))_1^*\bigr)\bigr],
\qquad
d_{\mathrm T}^{(p)}(X,Y)=\sup_{H\in\mathcal E_1}\mathbb E\bigl[q_p\bigl(|(H\cdot(X-Y))_1|\bigr)\bigr].
\end{equation*}
Then $d_{\mathrm E}^{(p)}$ and $d_{\mathrm T}^{(p)}$ are metrics on $\mathcal S$ satisfying
\begin{equation}\label{eq:equivalent-metric-comparison}
2^{-1/p}d_{\mathrm E}\leq d_{\mathrm E}^{(p)}\leq d_{\mathrm E},
\qquad
\kappa^{-1} d_{\mathrm E}^{(p)}\leq d_{\mathrm T}^{(p)} \leq d_{\mathrm E}^{(p)},
\end{equation}
where $\kappa = 2 + 24/(2\sqrt{2}-1)$.
In particular, both $d_{\mathrm E}^{(p)}$ and $d_{\mathrm T}^{(p)}$ induce the \'Emery topology $\mathcal T_{\mathrm E}$.
\end{proposition}

\begin{proof}
Fix $p\in[1,\infty]$ and write $q=q_p$.
For $p<\infty$ and $r\geq 0$, the inequalities $\max\{1,r^p\}\leq1+r^p\leq2\max\{1,r^p\}$, together with $r/(1\vee r)=1\wedge r$, imply
\begin{equation*}
2^{-1/p}(1\wedge r)\leq q(r)\leq1\wedge r,\qquad r\geq0.
\end{equation*}
For $p=\infty$, the same inequalities are valid by the definition of $q_\infty$.
Taking expectations and suprema over $\mathcal E_1$ establishes the first pair of inequalities in \eqref{eq:equivalent-metric-comparison}.

For the remainder of the proof, we use that $q$ is continuous, nondecreasing and concave, with $q(0)=0$.
Indeed, for $p<\infty$, its derivative $q'(r)=(1+r^p)^{-1-1/p}$, $r>0$, is positive and nonincreasing, while for $p=\infty$ these properties of $q$ follow from $q(r)=1\wedge r$.
By concavity, $q(\lambda r)\geq\lambda q(r)+(1-\lambda)q(0)=\lambda q(r)$ for $\lambda\in[0,1]$ and $r\geq0$.
For $a,b\geq0$ with $r=a+b>0$, it follows that $q(a)+q(b)\geq\frac{a}{r}q(r)+\frac{b}{r}q(r)=q(a+b)$, so $q$ is subadditive.
Taking $\lambda=1/c$ and replacing $r$ by $cr$ yields $q(cr)\leq cq(r)$ for $c\geq1$.
Since $|(H\cdot(X-Y))_1|\leq(H\cdot(X-Y))_1^*$, monotonicity of $q$ implies $d_{\mathrm T}^{(p)}\leq d_{\mathrm E}^{(p)}$.

To prove $d_{\mathrm E}^{(p)}\leq \kappa d_{\mathrm T}^{(p)}$, we apply the pathwise Davis inequality \citep[Theorem~1.2]{beiglboeck15pathwise}.
Fix $X,Y\in\mathcal S$, $H\in\mathcal E_1$, and a partition $\pi_H$ of $[0,1]$ for $H$, and put $Z=X-Y$.
On any refinement $\pi=\{0=t_0<\cdots<t_n=1\}$ of $\pi_H$, set $U_{-1}=0$, $U_i=(H\cdot Z)_{t_i}$, $\Delta U_i=U_i-U_{i-1}$, $Q_i=\bigl(\sum_{j=0}^i(\Delta U_j)^2\bigr)^{1/2}$, and $M_i=\max_{0\leq j\leq i}|U_j|$, $0\leq i\leq n$.
By the pathwise Davis inequality,
\begin{equation*}
M_n\leq6Q_n+2\sum_{i=0}^{n-1}h_i\Delta U_{i+1},\qquad h_i=\frac{U_i}{(Q_i^2+M_i^2)^{1/2}}.
\end{equation*}
Since $h_i$ is $\mathcal F_{t_i}$-measurable and $|h_i|\leq1$, the process $K=H\sum_{i=0}^{n-1}h_i\mathbf1_{(t_i,t_{i+1}]}$ belongs to $\mathcal E_1$ and satisfies $(K\cdot Z)_1=\sum_{i=0}^{n-1}h_i\Delta U_{i+1}$ by associativity of stochastic integration.
Consequently, monotonicity and subadditivity of $q$, together with $q(cr)\leq cq(r)$, imply
\begin{equation}\label{eq:emery-davis-reduction}
\mathbb E[q(M_n)]\leq6\mathbb E[q(Q_n)]+2\mathbb E[q(|(K\cdot Z)_1|)]\leq6\mathbb E[q(Q_n)]+2d_{\mathrm T}^{(p)}(X,Y).
\end{equation}

To bound $\mathbb E[q(Q_n)]$, equip $\{-1,1\}^{n+1}$ with the uniform distribution and denote the corresponding expectation by $\mathbb E_\varepsilon$.
The coordinate maps $\varepsilon\mapsto\varepsilon_i$, $i=0,\ldots,n$, are independent Rademacher random variables.
For each fixed $\varepsilon\in\{-1,1\}^{n+1}$, set $K^\varepsilon=H\bigl(\varepsilon_0\mathbf1_{\{0\}}+\sum_{i=0}^{n-1}\varepsilon_{i+1}\mathbf1_{(t_i,t_{i+1}]}\bigr)$ and $R_\varepsilon=(K^\varepsilon\cdot Z)_1=\sum_{i=0}^n\varepsilon_i\Delta U_i$.
Since $K^\varepsilon\in\mathcal E_1$, we have $\mathbb E[q(|R_\varepsilon|)]\leq d_{\mathrm T}^{(p)}(X,Y)$.

By the $L^1$ Khintchine inequality \citep[Theorem~1]{szarek76best} and orthogonality of the Rademacher variables,
\begin{equation*}
\tfrac1{\sqrt2}Q_n \leq \mathbb E_\varepsilon[|R_\varepsilon|],
\qquad
\mathbb E_\varepsilon[R_\varepsilon^2]=Q_n^2.
\end{equation*}
Furthermore, $v-\tfrac14v^2\leq1\wedge v$ for $v\geq0$, since $v-\tfrac14v^2\leq v$ and $v-\tfrac14v^2=1-\tfrac14(v-2)^2\leq1$.
For $s\geq0$ and $t>0$, set $\lambda=1\wedge(s/t)$.
Since $\lambda t\leq s$, monotonicity and concavity of $q$ imply $q(s)\geq q(\lambda t)\geq\lambda q(t)$.
Hence, on $\{Q_n>0\}$,
\begin{equation*}
\mathbb E_\varepsilon[q(|R_\varepsilon|)] \geq q(Q_n)\mathbb E_\varepsilon\left[1\wedge\frac{|R_\varepsilon|}{Q_n}\right] \geq q(Q_n)\left(\frac{\mathbb E_\varepsilon[|R_\varepsilon|]}{Q_n}-\frac{\mathbb E_\varepsilon[R_\varepsilon^2]}{4Q_n^2}\right) \geq q(Q_n)\left(\frac{1}{\sqrt2}-\frac14\right).
\end{equation*}
On $\{Q_n=0\}$, we have $\mathbb E_\varepsilon[q(|R_\varepsilon|)]=q(Q_n)=0$, since $R_\varepsilon=0$ for every $\varepsilon$.
Taking expectations and using that $\mathbb E_\varepsilon$ is a finite sum, we obtain $(1/\sqrt2-1/4)\mathbb E[q(Q_n)]\leq\mathbb E_\varepsilon\mathbb E[q(|R_\varepsilon|)]\leq d_{\mathrm T}^{(p)}(X,Y)$.
Since $2+6/(1/\sqrt2-1/4)=\kappa$, \eqref{eq:emery-davis-reduction} yields $\mathbb E[q(M_n)]\leq\kappa d_{\mathrm T}^{(p)}(X,Y)$.

To pass from the discrete maxima $M_n$ to $(H\cdot Z)_1^*$, let $\pi_m=\pi_H\cup\{k2^{-m}:k=0,\ldots,2^m\}$, $m\in \mathbb N$.
Since $\bigcup_{m\in\mathbb N}\pi_m$ is dense in $[0,1]$ and $1\in\pi_m$, right-continuity of $H\cdot Z$ implies $\max_{t\in\pi_m}|(H\cdot Z)_t| \nearrow(H\cdot Z)_1^*$, $\mathbb P$-almost surely.
By continuity and monotonicity of $q$, the monotone convergence theorem yields
\begin{equation*}
\mathbb E[q((H\cdot Z)_1^*)]=\lim_{m\to\infty}\mathbb E\Bigl[q\Bigl(\max_{t\in\pi_m}|(H\cdot Z)_t|\Bigr)\Bigr]\leq \kappa d_{\mathrm T}^{(p)}(X,Y).
\end{equation*}
Taking the supremum over $H\in\mathcal E_1$ shows that $d_{\mathrm E}^{(p)}\leq \kappa d_{\mathrm T}^{(p)}$.

Finally, fix $H\in\mathcal E_1$ and let $A_H$ denote either of the maps $V\mapsto(H\cdot V)_1^*$ and $V\mapsto|(H\cdot V)_1|$ on $\mathcal S$.
For $X,Y,W\in\mathcal S$, linearity of stochastic integration and the triangle inequality yield $A_H(X-Y)\leq A_H(X-W)+A_H(W-Y)$.
By monotonicity and subadditivity of $q$, we have $q(A_H(X-Y))\leq q(A_H(X-W))+q(A_H(W-Y))$.
Taking expectations and suprema over $H\in\mathcal E_1$ establishes the triangle inequalities for $d_{\mathrm E}^{(p)}$ and $d_{\mathrm T}^{(p)}$.
Both are nonnegative and symmetric by construction, and satisfy $d_{\mathrm E}^{(p)}(X,X)=d_{\mathrm T}^{(p)}(X,X)=0$ for every $X\in\mathcal S$.
Moreover, \eqref{eq:equivalent-metric-comparison} implies $d\leq d_{\mathrm E}\leq2^{1/p}\kappa d$ for $d\in\{d_{\mathrm E}^{(p)},d_{\mathrm T}^{(p)}\}$, so $d(X,Y)>0$ whenever $X\neq Y$.
Since $d_{\mathrm E}$ is a metric inducing $\mathcal T_{\mathrm E}$, both $d_{\mathrm E}^{(p)}$ and $d_{\mathrm T}^{(p)}$ therefore induce $\mathcal T_{\mathrm E}$.
\end{proof}

In Wasserstein GANs, the supremum in~\eqref{eq:ipm} over the class $\mathcal H$ of $1$-Lipschitz functions on the state space of $X$ is restricted to a parametrized family of neural networks.
In the same spirit, we restrict the supremum in~\eqref{eq:emery} over the class $\mathcal E_1$ of elementary predictable processes uniformly bounded by one to a subclass that is represented by neural networks.
To this end, we follow \citet{arandjelovic26algorithmic}, whose construction for $\mathbb R^d$-valued observation processes extends directly to observations in separable real Banach spaces $E$.
We recall that for each $m\in\mathbb N$, the canonical identification $(E^m)^*\cong(E^*)^m$ associates $(\ell_1,\ldots,\ell_m)\in(E^*)^m$ with the functional $(x_1,\ldots,x_m)\mapsto\sum_{j=1}^m\ell_j(x_j)$, and that separability of $E$ ensures that $\sigma((E^m)^*)=\mathcal B(E^m)$.
\begin{definition}\label{def:discriminator-class}
Let $\psi\from\mathbb R\to\mathbb R$ be Borel-measurable.
\begin{enumerate}[label=(\Alph*)]
\item For $m\in\mathbb N$, we denote by $\mathcal{NN}((E^m)^*, \psi)$ the real linear span of all functions of the form
\begin{equation*}
(x_1,\ldots,x_m)\mapsto \psi\Biggl(\sum_{j=1}^m\ell_j(x_j)+b\Biggr),
\qquad x_j\in E,\; b\in\mathbb R,\; \ell_j\in E^*.
\end{equation*}
\item For each $t\in[0,1]$, we denote by $\mathcal{NN}_t(\psi)$ the class of all random variables of the form $f(O_{s_1},\ldots,O_{s_m})$, where $m\in\mathbb N$, $0\le s_1<\cdots<s_m\le t$, and $f\in\mathcal{NN}((E^m)^*,\psi)$.
\item We denote by $\mathcal E(\psi)$ the class of all processes of the form~\eqref{eq:elementary} with $\eta\in\mathcal{NN}_0(\psi)$ and $\xi_i\in\mathcal{NN}_{t_i}(\psi)$ for $i=0,\ldots,n-1$.
\end{enumerate}
For $m\in\mathbb N$, we write $\mathcal E(\psi)^m$ for the class of $\mathbb R^m$-valued processes with components in $\mathcal E(\psi)$.
\end{definition}
Henceforth, we assume $\psi$ to be bounded, Borel-measurable, and sigmoidal, the latter condition meaning that $\lim_{x\to-\infty}\psi(x)=0$ and $\lim_{x\to\infty}\psi(x)=1$.
To work with processes uniformly bounded by one, we set $\mathcal E_1(\psi)\coloneqq\{\tanh(H)\mid H\in\mathcal E(\psi)\}$.
A straightforward adaptation of the proofs of Theorems~2.16, 3.8 and 4.5 in \citet{arandjelovic26algorithmic} shows that $\mathcal{NN}((E^m)^*, \psi)$ is dense in $L^p(\mu)$ for every $m\in\mathbb N$, $p\in[1,\infty)$ and every finite Borel measure $\mu$ on $E^m$, that $\mathcal{NN}_t(\psi)$ is dense in $L^p(\Omega, \mathcal F_t, \mathbb P)$ for every $t\in [0,1]$ and $p\in[1,\infty)$, and that $\{ V\cdot X \mid V\in\mathcal E_1(\psi) \}$ is dense in $\{ V\cdot X \mid V\in L(X),\; |V|\le 1\}$ with respect to the semimartingale topology for every $X\in \mathcal S$.

\begin{example}
Many objects in quantitative finance and actuarial science, such as interest-rate term structures, forward variance curves, and forward mortality surfaces, are naturally modeled as infinite-dimensional quantities.
Such objects can be represented by the Banach-space-valued observation process $O$ introduced above.
To illustrate this, consider the Heath--Jarrow--Morton framework in its Musiela parametrization.
Let $f(t,T)$ denote the instantaneous forward rate at time $t$ for maturity $T$, and take $O_t=r_t$, where $r_t(x)=f(t,t+x)$ for $x\geq0$.
A natural state space for the forward-rate curve $r_t$ is the Filipovi\'c space \citep{filipovic01consistency} $H_\beta$, a separable Hilbert space consisting of absolutely continuous functions $h\from\mathbb R_+\to\mathbb R$ satisfying
\begin{equation*}
\|h\|_\beta^2
=|h(0)|^2+\int_0^\infty |h'(x)|^2e^{\beta x}\,\mathrm dx<\infty,
\end{equation*}
where $\beta>0$.
Since $H_\beta$ is a Hilbert space, the Riesz representation theorem identifies $(H_\beta^m)^*$ with $H_\beta^m$ for every $m\in\mathbb N$, via $\ell(h_1,\ldots,h_m)=\sum_{j=1}^m\langle h_j,g_j\rangle_\beta$ for some $g_1,\ldots,g_m\in H_\beta$.
In particular, every $\xi\in\mathcal{NN}_t(\psi)$, $t\in[0,1]$, can be written as
\begin{equation*}
\xi=\sum_{k=1}^N a_k\psi\Biggl(\sum_{j=1}^m\Bigl[r_{s_j}(0)g_{kj}(0)+\int_0^\infty r_{s_j}'(x)g_{kj}'(x)e^{\beta x}\,\mathrm dx\Bigr]+b_k\Biggr),
\end{equation*}
for some $N,m\in\mathbb N$, $0\le s_1<\cdots<s_m\le t$, $a_k,b_k\in\mathbb R$, and $g_{kj}\in H_\beta$.
\end{example}

Having introduced $\mathcal E_1(\psi)$ and motivated its use as the discriminator class by the density of $\{V\cdot X\mid V\in\mathcal E_1(\psi)\}$ in $\{ V\cdot X \mid V\in L(X),\; |V|\le 1\}$ with respect to the semimartingale topology for every $X\in\mathcal S$, we next consider the choice of a suitable generator class.
A natural starting point is provided by \citet[Theorem~4.5]{arandjelovic26algorithmic}, who establish density of stochastic integrals with integrands from $\mathcal E(\psi)$ and semimartingale integrators $X$ in $\{H\cdot X\mid H\in L(X)\}$ with respect to the semimartingale topology.
These results suggest constructing generators as stochastic integrals of elements from $\mathcal E(\psi)$ with respect to a prescribed vector-valued semimartingale $Y$.
\begin{definition}\label{def:generator-class}
Given an $\mathbb R^m$-valued semimartingale $Y=(Y^1,\ldots,Y^m)$, we denote by $\mathcal G(Y,\psi)$ the class of all processes $G$ admitting a representation
\begin{equation*}
G=\xi+\int_{(0,\cdot]}V_s^\top\,\mathrm dY_s,
\end{equation*}
for some $\xi\in\mathcal{NN}_0(\psi)$ and $V\in\mathcal E(\psi)^m$.
\end{definition}
We also define the linear space $\mathcal I(Y)\coloneqq\{\xi+\int_{(0,\cdot]}V_s^\top\,\mathrm dY_s\,:\,\xi\in L^0(\mathcal F_0),\ V\in L(Y)\}$, so that $\mathcal G(Y,\psi)\subseteq\mathcal I(Y)$.
For later use, recall that an $\mathbb R^m$-valued $\mathbb F$-local martingale $M$ is said to have the predictable representation property if every $\mathbb F$-local martingale $N$ can be written as $N=N_0+\int_{(0,\cdot]}H_s^\top\,\mathrm dM_s$ for some predictable, $M$-integrable process $H$.
Given a predictable process $B$ of finite variation, we further denote by $V(B)$ its total variation process.

Having introduced the families $\mathcal E_1(\psi)$ and $\mathcal G(Y,\psi)$, we now formulate the unconditional adversarial optimization problem.
To this end, let $X\in\mathcal S$ be a semimartingale that we wish to approximate, and let $Y\in\mathcal S^m$ be a given $\mathbb R^m$-valued semimartingale driving every $G\in\mathcal G(Y,\psi)$.
Let $d$ be an arbitrary but fixed metric from the set $\{d_{\mathrm E}^{(p)},d_{\mathrm T}^{(p)}\mid p\in[1,\infty]\}$ with the associated function $q=q_p$ and, for each $H\in\mathcal E_1$ with the corresponding function $A_H$, let $d_H(X,Y) = \mathbb E[q(A_H(X-Y))]$, so that $d(X,Y)=\sup_{H\in\mathcal E_1}d_H(X,Y)$ for any $X,Y\in\mathcal S$.
We consider the minimax problem
\begin{equation}\label{eq:unconditional-minimax}
\inf_{G\in\mathcal G(Y,\psi)}\sup_{H\in\mathcal E_1(\psi)} d_H(X,G).
\end{equation}
We may regard the generator and discriminator processes $G$ and $H$ as two players in a zero-sum game, the former seeking to approximate $X$ with respect to $d_H$ and the latter seeking to maximize the discrepancy $d_H(X,G)$ between $X$ and $G$.
Although the minimax problem \eqref{eq:unconditional-minimax} is formulated over $\mathcal E_1(\psi)$ and $\mathcal G(Y,\psi)$ rather than over $\mathcal E_1$ and $\mathcal I(Y)$, Theorems~\ref{thm:countable-representation} and~\ref{thm:density-best-approximation} below show that these restrictions leave the optimal approximation error unchanged.

The problem \eqref{eq:unconditional-minimax} can be extended to the conditional setting, whereby a real-valued random variable $C$ with $\mu = \mathcal L(C)$ indexes a family of semimartingale models $(X^c)_{c\in\mathbb R}$.
To this end, we consider the initial enlargement $\mathbb G=(\mathcal G_t)_{t\in[0,1]}$ of $\mathbb F$ by $\sigma(C)$ and regular conditional probabilities $\mathbb P^c\coloneqq\mathbb P(\cdot\mid C=c)$ on $(\Omega,\mathcal G_1^0)$, where $\mathcal G_t^0\coloneqq\sigma(C)\vee\mathcal F_t^0$ and $\mathcal G_t\coloneqq\sigma(\mathcal G_t^0\cup\mathcal N_{\mathbb P})$.
We extend each $\mathbb P^c$ to the $\mathbb P^c$-completion of $\mathcal G_1^0$ and set $\mathcal F_t^c\coloneqq\sigma(\mathcal F_t^0\cup\mathcal N_{\mathbb P^c})$.
We consider $(\mathbb P,\mathbb G)$-semimartingales $X$ and $Y$ with c\`adl\`ag paths for every $\omega\in\Omega$ such that $X_t$ and $Y_t$ are $\mathcal G_1^0$-measurable for every $t\in[0,1]$.
We assume that $\mathbb G$ and, for $\mu$-almost every $c$, $\mathbb F^c$ are right-continuous.
As shown in the proof of Theorem~\ref{thm:disintegration}, the processes $X$ and $Y$, denoted by $X^c$ and $Y^c$ under $\mathbb P^c$, are $(\mathbb P^c,\mathbb F^c)$-semimartingales for $\mu$-almost every $c$.
In the enlarged filtration $\mathbb G$, the neural networks defining the discriminator and generator coefficients depend on both the observation process $O$ and $C$, and we denote the resulting classes by $\mathcal E_1^C(\psi)$ and $\mathcal G^C(Y,\psi)$.
The conditional approximation problem consists in minimizing the average discrepancy between $X^c$ and $G^c$ over conditional generators $G\in\mathcal G^C(Y,\psi)$,
\begin{equation}\label{eq:conditional-problem}
\inf_{G\in\mathcal G^C(Y,\psi)}\int d^c(X^c,G^c)\,\mu(\mathrm dc),
\end{equation}
where $G^c$ denotes $G$ under $\mathbb P^c$ and $d^c$ the metric under $(\mathbb P^c,\mathbb F^c)$.
Rather than considering a separate optimization problem for each $c$, this formulation seeks to approximate the entire family $(X^c)_{c\in\mathbb R}$ through a single generator $G\in \mathcal G^C(Y,\psi)$ by minimizing the approximation error averaged over $\mu$.
Although the conditional distributions in \eqref{eq:conditional-problem} are generally not available for direct simulation, Theorem~\ref{thm:disintegration} below establishes a disintegration formula yielding an equivalent expression over $\mathcal E_1^C(\psi)$ and $\mathcal G^C(Y,\psi)$ using joint samples of $(X,Y,O,C)$, thereby providing a computational perspective on conditioned stochastic dynamics in the broader setting of filtration enlargement studied by \citet{jeulin78grossissement,jacod85grossissement,baudoin02conditioned}.

\section{Representation, approximation, and disintegration}\label{sec:theoretical-results}
In studying \cref{eq:unconditional-minimax} and \cref{eq:conditional-problem}, we must distinguish universal approximation of stochastic processes, as established in \citet[Section~4]{arandjelovic26algorithmic}, from optimization over the entire class $\mathcal E_1$.
Indeed, ucp approximation of stochastic processes does not, by itself, directly translate to the optimization problems \eqref{eq:unconditional-minimax} and \eqref{eq:conditional-problem}, because suprema over $\mathcal E_1$ are involved.
For comparison, consider the sequence $X_t^n=\sin(2\pi nt)/(2\pi n)$ of deterministic semimartingales, for which, since $\| X^n\|_\infty = (2\pi n)^{-1}\to0$, $H\cdot X^n\to0$ uniformly on $[0,1]$ for every $H\in\mathcal E_1$.
Nevertheless, choosing $H^n\in\mathcal E_1$ with $H_0^n=1$ and $H_t^n=\lim_{s\uparrow t}\operatorname{sgn}(\cos(2\pi ns))$ for $t>0$ yields
\begin{equation*}
\sup_{H\in\mathcal E_1}\mathbb E\bigl[1\wedge(H\cdot X^n)_1^*\bigr] \geq \mathbb E\bigl[1\wedge |(H^n\cdot X^n)_1|\bigr] =1\wedge\int_0^1|\cos(2\pi nt)|\,\mathrm dt =\frac2\pi,
\end{equation*}
so $X^n$ does not converge to zero in $(\mathcal S, \mathcal T_{\mathrm E})$, despite convergence against every $H\in\mathcal E_1$.

Recall that for any $H$ of the form~\eqref{eq:elementary} on a partition $0=t_0<\cdots<t_N=1$ and any real-valued c\`adl\`ag process $Z$, the elementary stochastic integral is defined as
\begin{equation}\label{eq:elementary-integral}
(H\cdot Z)_t=\eta Z_0+\sum_{i=0}^{N-1}\xi_i\bigl(Z_{t\wedge t_{i+1}}-Z_{t\wedge t_i}\bigr),\qquad t\in[0,1].
\end{equation}
We first establish a general approximation result used in the proofs below, the proof of which is deferred to Appendix~\ref{sec:auxiliary}.

\begin{lemma}\label{lem:elementary-approximation}
Let $(\Omega,\mathcal F,\mathbb P,\mathbb F)$ be a filtered probability space satisfying the usual conditions.
Set $D=\mathbb Q\cap[0,1]$ and let $b\in(0,\infty]$.
For every $r\in D$, let $\mathcal A_r$ be an $L^2$-dense subset of $\{\xi\in L^\infty(\mathcal F_r):\|\xi\|_\infty\leq b\}$.
Then every $H\in\mathcal E$ with $\|H\|_\infty\leq b$ admits a sequence $(H^n)_{n\in\mathbb N}$ of the form~\eqref{eq:elementary} with $t_i\in D$, $\eta\in \mathcal A_0$, and $\xi_i\in \mathcal A_{t_i}$, such that, for every real-valued c\`adl\`ag process $Z$,
\begin{equation*}
\bigl((H^n-H)\cdot Z\bigr)_1^*\rightarrow0\qquad\mathbb P\text{-almost surely}.
\end{equation*}
If $Z\in\mathcal S$, then $H^n\cdot Z\to H\cdot Z$ in $\mathcal T_{\mathrm E}$.
\end{lemma}

We now investigate the effect of restricting the supremum in the definition of the \'Emery metric $d_{\mathrm E}$ from $\mathcal E_1$ to the strictly smaller class $\mathcal E_1(\psi)$.
That this restriction can be substantial, despite the density of $\mathcal E(\psi)$ in $\mathcal E$ for the ucp topology \citep[cf.][proof of Proposition~4.2]{arandjelovic26algorithmic}, is illustrated in Example~4.3 of \citet{arandjelovic26algorithmic}.
It presents a family $(H_i)_{i\in I}$ of processes in $\mathcal E$ indexed by the infinite-dimensional Hilbert space $I = L^2([0,1])$, for which $\{i\in I\,:\, H_i\in\mathcal E(\psi)\}$ is contained in a countable union of compact sets with empty interior.
Nevertheless, Theorem~\ref{thm:countable-representation} below shows that a single sequence from $\mathcal E_1(\psi)$ suffices to represent every metric defined in Proposition~\ref{prop:equivalent-emery-metrics}.

\begin{theorem}[Countable representation]\label{thm:countable-representation}
There exists a sequence $(H_j)_{j\in\mathbb N}$ in $\mathcal E_1(\psi)$ such that, for any $d\in\{d_{\mathrm E}^{(p)},d_{\mathrm T}^{(p)}\mid p\in[1,\infty]\}$,
\begin{equation*}
d(X,Y)=\sup_{j\in\mathbb N}d_{H_j}(X,Y), \qquad X,Y\in\mathcal S.
\end{equation*}
Moreover, for every $X\in\mathcal S$ and every nonempty $\mathcal T_{\mathrm E}$-compact set $\Gamma\subset\mathcal S$,
\begin{equation*}
\min_{G\in\Gamma}\max_{1\leq j\leq n}d_{H_j}(X,G)\underset{n\to\infty}{\nearrow}\min_{G\in\Gamma}\sup_{j\in\mathbb N}d_{H_j}(X,G)=\min_{G\in\Gamma}d(X,G).
\end{equation*}
In other words, the search for an optimal generator can be reduced to a sequence of optimization problems, each involving only finitely many discriminators from $\mathcal E_1(\psi)$.
\end{theorem}

\begin{proof}
Let $D=\mathbb Q\cap[0,1]$, set $D_r=D\cap[0,r]$ for $r\in D$, and write $\|\cdot\|_2$ for the $L^2$-norm.
By right-continuity of $O$, we have $\mathcal F_r=\sigma(O_s\,:\,s\in D_r)\vee\sigma(\mathcal N_{\mathbb P})$ for every $r\in D$.
Since $E$ is a separable Banach space, $\mathcal B(E)$ and therefore $\sigma(O_s : s\in D_r)$ are countably generated.
By \citet[Theorem~19.2(ii)]{billingsley95probability}, $L^2(\Omega,\sigma(O_s : s\in D_r),\mathbb P)$ is separable.
Since every $\mathcal F_r$-measurable random variable admits a $\sigma(O_s : s\in D_r)$-measurable version, $L^2(\Omega,\mathcal F_r,\mathbb P)$ is also separable.
We apply \citet[Theorem~3.8(a)]{arandjelovic26algorithmic} with $\Phi(u)=u^2$ to the family $(\ell(O_s))_{(s,\ell)\in D_r\times E^*}$, whose generated $\sigma$-field has $\mathbb P$-completion $\mathcal F_r$.
Consequently, $\mathcal{NN}_r(\psi)$ is dense in $L^2(\Omega,\mathcal F_r,\mathbb P)$, and the separability of $L^2(\Omega,\mathcal F_r,\mathbb P)$ yields a countable dense subset $\mathcal A_r\subset\mathcal{NN}_r(\psi)$.

Set $\mathcal C_r=\{\tanh(f)\,:\,f\in\mathcal A_r\}$.
For $\xi\in L^\infty(\mathcal F_r)$ with $|\xi|\leq1$ and $a\in(0,1)$, $\operatorname{arctanh}(a\xi)$ is bounded and therefore belongs to $L^2(\mathbb P)$.
Since the map $f\mapsto\tanh(f)$ is $1$-Lipschitz with respect to the $L^2$-norm,
\begin{equation*}
\inf_{c\in\mathcal C_r}\|c-\xi\|_2 \leq\inf_{f\in\mathcal A_r} \|f-\operatorname{arctanh}(a\xi)\|_2 +\|\xi-a\xi\|_2 =(1-a)\|\xi\|_2\leq1-a.
\end{equation*}
Letting $a\nearrow1$ shows that $\mathcal C_r$ is $L^2$-dense in $\{\xi\in L^\infty(\mathcal F_r)\,:\,\|\xi\|_\infty\leq1\}$.
We then denote by $\mathcal H$ the set of all processes of the form~\eqref{eq:elementary} with $t_i\in D$, $\eta\in \mathcal C_0$, and $\xi_i\in \mathcal C_{t_i}$.
Since $\mathcal H\subset\mathcal E_1(\psi)$ is countable, we enumerate it as $(H_j)_{j\in\mathbb N}$, and note that the construction is independent of $d$.

Let $H\in\mathcal E_1$.
Applying Lemma~\ref{lem:elementary-approximation} with $b=1$ and the coefficient families $\mathcal C_r$, we obtain a sequence $(H^n)_{n\in\mathbb N}$ in $\mathcal H$ such that $((H^n-H)\cdot Z)_1^*\to0$ almost surely for every $Z\in\mathcal S$.
Fix a metric $d$ with associated function $q=q_p$.
For $X,Y\in\mathcal S$, put $Z=X-Y$ and, depending on the metric $d$, let either $A(U)=U_1^*$ or $A(U)=|U_1|$.
Since, by the reverse triangle inequality, $|A(H^n\cdot Z)-A(H\cdot Z)|\leq((H^n-H)\cdot Z)_1^*$, we have $A(H^n\cdot Z)\to A(H\cdot Z)$ almost surely for either choice of $A$.

By definition, we have $d(X,Y)=\sup_{H\in\mathcal E_1}d_H(X,Y)$ with $d_H(X,Y)= \mathbb E[q(A(H\cdot(X-Y)))]$.
Since $q$ is continuous and takes values in $[0,1]$, dominated convergence yields
\begin{equation}\label{eq:countable-metric-representation}
d_H(X,Y)=\lim_{n\to\infty}d_{H^n}(X,Y)\leq\sup_{j\in\mathbb N}d_{H_j}(X,Y)\leq d(X,Y).
\end{equation}
Taking the supremum in~\eqref{eq:countable-metric-representation} over $H\in\mathcal E_1$ proves the first assertion.

For $X\in\mathcal S$ being fixed, we define the functions $F_n(G)=\max_{1\leq j\leq n}d_{H_j}(X,G)$ and $F(G)=d(X,G)$ on $\mathcal S$.
We recall from the proof of Proposition~\ref{prop:equivalent-emery-metrics} that $q$ is nondecreasing and subadditive.
Together with linearity of stochastic integration and the triangle inequality for either choice of $A$, these properties imply
\begin{equation}\label{eq:countable-discriminator-continuity}
|d_H(X,G)-d_H(X,G')|\leq d_H(G,G')\leq d(G,G'),\qquad H\in\mathcal E_1,\quad G,G'\in\mathcal S.
\end{equation}
By Proposition~\ref{prop:equivalent-emery-metrics}, the metric $d$ induces $\mathcal T_{\mathrm E}$, hence $F$ and $F_n$ are continuous for $\mathcal T_{\mathrm E}$, the latter function being the maximum over finitely many continuous functions.
Moreover, the first assertion yields $F_n\nearrow F$ pointwise on $\mathcal S$.
Dini's theorem \citep[Theorem~7.13]{rudin76principles} therefore implies uniform convergence of $F_n$ to $F$ on any nonempty $\mathcal T_{\mathrm E}$-compact set $\Gamma\subset\mathcal S$, hence
\begin{equation*}
0\leq\min_{G\in\Gamma}F(G)-\min_{G\in\Gamma}F_n(G)\leq\sup_{G\in\Gamma}\bigl(F(G)-F_n(G)\bigr)\rightarrow0.
\end{equation*}
Together with the monotonicity of the sequence $(F_n)_{n\in \mathbb N}$ on $\mathcal S$, this proves the second assertion.
\end{proof}

Using the estimate \eqref{eq:countable-discriminator-continuity} and symmetry of $d_H$, we have $|d_H(X,Z)-d_H(X',Z')|\leq d(X,X')+d(Z,Z')$ for every $H\in\mathcal E_1$.
Hence, for any nonempty $\mathcal T_{\mathrm E}$-compact set $\Gamma\subset\mathcal S$, the functions $(X,Z)\mapsto\max_{1\leq j\leq n}d_{H_j}(X,Z)$ and $(X,Z)\mapsto d(X,Z)$ are continuous on $\Gamma\times \Gamma$, which is compact in the product topology.
The first assertion of Theorem~\ref{thm:countable-representation}, together with Dini's theorem \citep[Theorem~7.13]{rudin76principles}, yields
\begin{equation*}
\sup_{X,Z\in \Gamma}\bigl(d(X,Z)-\max_{1\leq j\leq n}d_{H_j}(X,Z)\bigr)\rightarrow0,\qquad n\to\infty.
\end{equation*}
In other words, on any compact set of semimartingales, all pairwise distances can be approximated to arbitrary accuracy by a finite family of discriminators from $\mathcal E_1(\psi)$.

The compactness requirement for $\Gamma$ cannot be omitted in general, as illustrated by the deterministic semimartingales $X_t^k=\sin(2\pi kt)/(2\pi k)$ considered above.
Indeed, for each $H_j$, one has $(H_j\cdot X^k)_1^*\to0$ as $k\to\infty$, whereas choosing $H^k\in\mathcal E_1$ with $H_0^k=1$ and $H_t^k=\lim_{s\uparrow t}\operatorname{sgn}(\cos(2\pi ks))$ for $t>0$ yields $A(H^k\cdot X^k)=2/\pi$ for either choice of $A$, and hence $d(0,X^k)\geq q(2/\pi)$ for every $k$.
Consequently, for $\Gamma=\{X^k\mid k\in\mathbb N\}$,
\begin{equation*}
\sup_{n\ge1}\inf_{G\in\Gamma}\max_{1\le j\le n}d_{H_j}(0,G)=0<q(2/\pi)\leq\inf_{G\in\Gamma}d(0,G).
\end{equation*}
To see that the set $\Gamma$ is not $\mathcal T_{\mathrm E}$-compact, suppose that $\Gamma$ were $\mathcal T_{\mathrm E}$-compact.
Then $(X^k)_{k\in\mathbb N}$ would admit a $\mathcal T_{\mathrm E}$-convergent subsequence with limit in $\Gamma$.
However, convergence in $\mathcal T_{\mathrm E}$ implies ucp convergence, while, as seen above, $\|X^k\|_\infty\to0$, which must therefore also hold along every subsequence.
Hence, the limit of this subsequence must be $0\notin\Gamma$, yielding a contradiction.

We next investigate approximation by generators in $\mathcal G(Y,\psi)$.
Unlike $\mathcal E_1(\psi)$, the family $\mathcal G(Y,\psi)$ depends on the driving semimartingale $Y$.
\begin{theorem}[Countable density]\label{thm:density-best-approximation}
For every $m\in\mathbb N$, there exists a sequence $(\xi_j,V_j)_{j\in\mathbb N}$ in $\mathcal{NN}_0(\psi)\times\mathcal E(\psi)^m$ such that, for every $Y\in\mathcal S^m$,
\begin{equation}\label{eq:density-best-closure}
\overline{\bigl\{\xi_j+V_j\cdot Y\, :\, j\in\mathbb N\bigr\}}^{\mathcal T_{\mathrm E}}=\overline{\mathcal G(Y,\psi)}^{\mathcal T_{\mathrm E}}=\mathcal I(Y).
\end{equation}
In particular, $\mathcal G(Y,\psi)$ is dense in $\mathcal I(Y)$ and $\mathcal I(Y)$ is closed in the \'Emery topology.
\end{theorem}

\begin{proof}
Let $D=\mathbb Q\cap[0,1]$, and for each $r\in D$ let $\mathcal A_r\subset\mathcal{NN}_r(\psi)$ be the countable dense subset of $L^2(\Omega,\mathcal F_r,\mathbb P)$ constructed in the proof of Theorem~\ref{thm:countable-representation}.
Replacing each $\mathcal A_r$ by the $\mathbb Q$-linear span of $\bigcup_{s\in D,\,s\le r}\mathcal A_s$, we may assume that $\mathcal A_r$ is a $\mathbb Q$-vector space and that $\mathcal A_s\subseteq\mathcal A_r$ whenever $s\le r$.
Let $\mathcal V_m$ denote the set of processes of the form $\sum_{i=0}^{n-1}a_i\mathbf1_{(r_i,r_{i+1}]}$, with $r_i,r_{i+1}\in D$ and $a_i\in\mathcal A_{r_i}^m$.
Since $\mathcal A_0$ and $\mathcal V_m$ are countable, we may enumerate $\mathcal A_0\times\mathcal V_m$ as $(\xi_j,V_j)_{j\in\mathbb N}$.

For $Y\in\mathcal S^m$, let $\mathcal K_Y$ denote the closure of $\{V\cdot Y\,:\,V\in\mathcal V_m\}$ in $\mathcal T_{\mathrm E}$.
Since $\mathcal S$ is a topological vector space under $\mathcal T_{\mathrm E}$, so scalar multiplication is continuous, and $\mathbb Q$ is dense in $\mathbb R$, $\mathcal K_Y$ is a closed real vector space.

We first show that $H\cdot Y\in\mathcal K_Y$ for every elementary predictable $\mathbb R^m$-valued process $H$ with $H_0=0$.
To this end, we apply Lemma~\ref{lem:elementary-approximation} with $b=\infty$ to each component of $H$.
Note that $0\in\mathcal A_0$, so the approximating processes may be chosen to have zero initial value, as noted in the proof of Lemma~\ref{lem:elementary-approximation}.
Since $\mathcal A_s\subseteq\mathcal A_r$ whenever $s\leq r$, we may represent the approximating processes on common refinements of their rational partitions, yielding a sequence $(V^n)_{n\in\mathbb N}$ in $\mathcal V_m$ such that $(V^n)^k\cdot Y^k\to H^k\cdot Y^k$ in $\mathcal T_{\mathrm E}$ for every $k=1,\ldots,m$.
By continuity of addition, $V^n\cdot Y\to H\cdot Y$ in $\mathcal T_{\mathrm E}$, hence $H\cdot Y\in\mathcal K_Y$.

Since $\mathcal K_Y$ contains the stochastic integrals of all elementary predictable $\mathbb R^m$-valued processes with zero initial value, the monotone class argument in the proof of \citet[Theorem~4.5]{arandjelovic26algorithmic}, applied coordinatewise, shows that $V\cdot Y\in\mathcal K_Y$ for every bounded predictable $\mathbb R^m$-valued process $V$ with $V_0=0$.
For general $V\in L(Y)$ with $V_0=0$, set $V^{(n)}=V\mathbf1_{\{|V|\le n\}}$.
By associativity of stochastic integration, $V^{(n)}\cdot Y=\mathbf1_{\{|V|\le n\}}\cdot(V\cdot Y)$, and dominated convergence for stochastic integrals \citep[Proposition~3]{emery79topologie} yields $V^{(n)}\cdot Y\to V\cdot Y$ in $\mathcal T_{\mathrm E}$.
Since $V^{(n)}\cdot Y\in\mathcal K_Y$ for every $n$ and $\mathcal K_Y$ is closed, we conclude that $V\cdot Y\in\mathcal K_Y$.

It remains to approximate the initial values $\xi\in L^0(\mathcal F_0)$.
Since $\mathcal A_0$ is dense in $L^2(\mathcal F_0)$ and $L^2(\mathcal F_0)$ is dense in $L^0(\mathcal F_0)$ for convergence in probability, every $\xi\in L^0(\mathcal F_0)$ admits a sequence $(\eta_n)_{n\in \mathbb N}$ in $\mathcal A_0$ converging to $\xi$ in probability.
Identifying $\mathcal F_0$-measurable random variables with constant semimartingales, the definition of $d_{\mathrm E}$ yields $d_{\mathrm E}(\eta_n,\xi)=\mathbb E[1\wedge|\eta_n-\xi|]\le\varepsilon+\mathbb P(|\eta_n-\xi|>\varepsilon)$ for every $\varepsilon>0$.
Consequently, $\eta_n\to\xi$ in $\mathcal T_{\mathrm E}$.
For $\xi\in L^0(\mathcal F_0)$ and $V\in L(Y)$ with $V_0=0$, choose $\eta_n\in\mathcal A_0$ and $W_n\in\mathcal V_m$ such that $\eta_n\to\xi$ and $W_n\cdot Y\to V\cdot Y$ in $\mathcal T_{\mathrm E}$.
By continuity of addition, $\eta_n+W_n\cdot Y\to\xi+V\cdot Y$ in $\mathcal T_{\mathrm E}$, so $\{\xi_j+V_j\cdot Y:j\in\mathbb N\}$ is dense in $\mathcal I(Y)$.

To see that $\mathcal I(Y)$ is closed in $\mathcal T_{\mathrm E}$, let $(Z_n)_{n\in\mathbb N}\subseteq\mathcal I(Y)$ converge to $Z\in\mathcal S$ in $\mathcal T_{\mathrm E}$.
Since convergence in $\mathcal T_{\mathrm E}$ implies ucp convergence, we have $Z_{n,0}\to Z_0$ in probability and hence $Z_n-Z_{n,0}\to Z-Z_0$ in $\mathcal T_{\mathrm E}$.
It follows from \citet[Theorem~V.4, p.~36]{memin80espaces} that the space $\{V\cdot Y\mid V\in L(Y),\,V_0=0\}$ is closed in $\mathcal T_{\mathrm E}$.
Since each $Z_n-Z_{n,0}$ belongs to this space, so does $Z-Z_0$.
As $Z_0\in L^0(\mathcal F_0)$, it follows that $Z\in\mathcal I(Y)$.
By construction, we have $\{\xi_j+V_j\cdot Y:j\in\mathbb N\}\subseteq\mathcal G(Y,\psi)\subseteq\mathcal I(Y)$.
Since the first set is dense in $\mathcal I(Y)$ and the latter is closed, \eqref{eq:density-best-closure} follows.
\end{proof}

Theorem~\ref{thm:density-best-approximation} implies that $\mathcal I(Y)$, equipped with the semimartingale topology, is a Polish space, since it is separable and closed in the completely metrizable space $\mathcal S$.
On the other hand, $\mathcal S$ itself is not separable, as the deterministic semimartingales $X^a=\mathbf1_{[a,1]}$, $a\in(0,1)$, satisfy $d_{\mathrm E}(X^a,X^b)=1$ whenever $a\neq b$.
Consequently, for any sequence $(Y^n)_{n\in\mathbb N}$ of finite-dimensional semimartingales, the union $\bigcup_{n\in\mathbb N}\mathcal I(Y^n)$ cannot be dense in $\mathcal S$, for otherwise the union of countable dense subsets of the spaces $\mathcal I(Y^n)$ would be a countable dense subset of $\mathcal S$, contradicting the non-separability of $\mathcal S$.
This shows that no finite choice of driving semimartingales can yield a class of generators rich enough to be dense in $\mathcal S$.

Under additional assumptions on the driving semimartingale $Y$, the optimal approximation error admits a characterization in terms of a linear projection onto $\mathcal I(Y)$.
\begin{proposition}[Best approximation]\label{prop:density-best-approximation}
Suppose that $Y=(B,M)$, where $B$ is a predictable process of finite variation, $M$ is a continuous local martingale with the predictable representation property, and $\mathrm d\operatorname{tr}\langle M\rangle\ll\mathrm d V(B)$.
Then there exists a canonical linear projection $\Pi_B\from\mathcal S\to\mathcal I(Y)$ such that, for any $d\in\{d_{\mathrm E}^{(p)},d_{\mathrm T}^{(p)}\mid p\in[1,\infty]\}$,
\begin{equation*}
\inf_{G\in\mathcal G(Y,\psi)}d(X,G)=d(X,\Pi_BX)=\mathbb E\bigl[q(V_1(X-\Pi_BX))\bigr], \qquad X\in\mathcal S.
\end{equation*}
\end{proposition}

\begin{proof}
Let $N^X+A^X$ be a semimartingale decomposition of $X-X_0$ into a local martingale $N^X$ and a c\`adl\`ag process $A^X$ of finite variation, both starting at zero.
Since $M$ is continuous and has the predictable representation property, every local martingale can be written as the sum of its initial value and a stochastic integral with respect to $M$ and is therefore continuous.
Hence the optional and predictable $\sigma$-fields coincide \citep[Chapter~IV, Corollary~5.7]{revuz99continuous}, so $A^X$ is predictable.

The decomposition $X-X_0=N^X+A^X$ is unique.
Indeed, if $X-X_0=N^1+A^1=N^2+A^2$, then $N^1-N^2=A^2-A^1$ is a continuous local martingale of finite variation, and hence constant.
Since $N^1_0=N^2_0=0$, this constant is zero.
In particular, $X-X_0$ is a special semimartingale, and by the predictable representation property of $M$, $N^X=H^X\cdot M$ for some $H^X\in L(M)$ with $H^X_0=0$.

The process $C=V(B-B_0)$ satisfies $C_0=0$ and is adapted, increasing, and c\`adl\`ag, hence optional and therefore predictable.
By \citet[Theorem~2.1(3)]{delbaen95absolutely}, there exist a predictable process $a^X$, a predictable process $R^X$ of finite variation starting at zero, and a predictable set $D_X\subset\Omega\times(0,1]$ such that $\int_{(0,1]}|a^X_s|\,\mathrm dC_s<\infty$ almost surely and
\begin{equation}\label{eq:density-best-decomposition}
A^X = a^X\cdot C+R^X,\qquad (\mathbf1_{D_X}\cdot C)_1=0,\qquad \mathbf1_{D_X}\cdot R^X=R^X,
\end{equation}
where $(\mathbf1_{D_X})_t(\omega)=\mathbf1_{D_X}(\omega,t)$.
In other words, $a^X\cdot C$ and $R^X$ are, respectively, the absolutely continuous and singular parts of $A^X$ with respect to $C$.

The processes $a^X\cdot C$ and $R^X$ in~\eqref{eq:density-best-decomposition} are unique.
Indeed, if $A^X=a^1\cdot C+R^1=a^2\cdot C+R^2$ with $\mathrm dR^1$ and $\mathrm dR^2$ singular with respect to $\mathrm dC$, then, pathwise, $(a^1-a^2)\,\mathrm dC=\mathrm d(R^2-R^1)$ is both absolutely continuous and singular with respect to $\mathrm dC$, and hence vanishes.

We define the map $\Pi_B$ by
\begin{equation*}
\Pi_BX=X_0+N^X+a^X\cdot C=X-R^X,
\end{equation*}
and note that $\Pi_B$ does not depend on the choice of $d$.
To show that $\Pi_BX\in\mathcal I(Y)$, we apply \citet[Theorem~2.1(3)]{delbaen95absolutely} to $B-B_0$ coordinate-wise.
Since $\mathrm dB\ll\mathrm dC$ holds pathwise by the definition of $C$, the singular part vanishes, yielding $\mathrm dB=b\,\mathrm dC$ for some predictable process $b$.
Taking total variations pathwise yields $\mathrm dC=|\mathrm dB|=|b|\,\mathrm dC$, and hence $|b|=1$, $\mathrm dC$-almost everywhere.
Consequently, $b^\top\,\mathrm dB = b^\top b\, \mathrm dC = |b|^2\, \mathrm dC = \mathrm dC$ and $a^X\cdot C=(a^Xb)\cdot(B-B_0)$.
Together with $N^X=H^X\cdot M$, this proves $\Pi_BX\in\mathcal I(Y)$.

Linearity of $\Pi_B$ follows from the linearity of $X\mapsto R^X$.
More precisely, let $X,Z\in\mathcal S$ and $\alpha,\beta\in\mathbb R$.
The canonical decomposition of $\alpha(X-X_0)+\beta(Z-Z_0)$ is given by the local martingale $\alpha N^X+\beta N^Z$ and the finite-variation process $\alpha A^X+\beta A^Z=(\alpha a^X+\beta a^Z)\cdot C+\alpha R^X+\beta R^Z$.
Since $\mathrm d(\alpha R^X+\beta R^Z)$ is singular with respect to $\mathrm dC$, uniqueness of the process $R^{\alpha X+\beta Z}$ yields $R^{\alpha X+\beta Z}=\alpha R^X+\beta R^Z$.
Consequently, $\Pi_B(\alpha X+\beta Z)=\alpha\Pi_BX+\beta\Pi_BZ$.

Let $G\in\mathcal I(Y)$.
Then $G=G_0+V\cdot Y$ for some $V\in L(Y)$ with $V_0=0$, and $G-G_0$ is a special semimartingale.
Write $V=(V^B,V^M)$ according to $Y=(B,M)$.
By \citet[Proposition~2]{jacod80integrales}, applied to the canonical decomposition $Y-Y_0=(0,M-M_0)+(B-B_0,0)$, the canonical decomposition of $G-G_0$ is
\begin{equation*}
G-G_0=\int_{(0,\cdot]}(V_s^M)^\top\,\mathrm dM_s+\int_{(0,\cdot]}(V_s^B)^\top\,\mathrm dB_s.
\end{equation*}
Since $\mathrm dB=b\,\mathrm dC$, the finite-variation part of $G-G_0$ is $\int_{(0,\cdot]}(V_s^B)^\top b_s\,\mathrm dC_s$ and is therefore absolutely continuous with respect to $C$.
Hence $R^G=0$, which shows that $\Pi_B$ is a projection.

Since $d$ induces the topology $\mathcal T_{\mathrm E}$ by Proposition~\ref{prop:equivalent-emery-metrics}, the map $G\mapsto d(X,G)$ is continuous in $\mathcal T_{\mathrm E}$.
Since $\Pi_B X\in \mathcal I(Y)$, \eqref{eq:density-best-closure} implies
\begin{equation*}
\inf_{G\in\mathcal G(Y,\psi)}d(X,G)=\inf_{G\in\mathcal I(Y)}d(X,G)\leq d(X, \Pi_B X).
\end{equation*}

Since $(\mathbf1_{D_X}\cdot C)_1=0$ and $\mathrm dB=b\,\mathrm dC$, we have $\mathbf1_{D_X}\cdot B=0$.
Moreover, $\mathrm d\operatorname{tr}\langle M\rangle\ll\mathrm dC$ implies that the continuous local martingale $\mathbf1_{D_X}\cdot M$ has zero quadratic variation and is therefore constant.
Since it starts at zero, it vanishes.
Recall that $N^X=H^X\cdot M$ and that every $G\in\mathcal I(Y)$ can be written, up to a random constant, as a stochastic integral with respect to $Y=(B,M)$.
By associativity of the stochastic integral, $\mathbf1_{D_X}\cdot N^X=0$ and $\mathbf1_{D_X}\cdot G=0$ for every $G\in\mathcal I(Y)$.
Together with \eqref{eq:density-best-decomposition}, this yields
\begin{equation}\label{eq:singular-residual}
\mathbf1_{D_X}\cdot(X-G)=R^X,\qquad G\in\mathcal I(Y).
\end{equation}

By \citet[Theorem~2.1(2)]{delbaen95absolutely}, there exists a predictable process $\rho^X$ taking values in $\{-1,1\}$ such that $\mathrm dR^X=\rho^X\,\mathrm dV(R^X)$.
Set $K^X=\mathbf1_{D_X}\rho^X$.
Since $(\rho^X)^2=1$, associativity of stochastic integration and \eqref{eq:singular-residual} yield
\begin{equation*}
K^X\cdot(X-G)=\rho^X\cdot R^X=V(R^X),\qquad G\in\mathcal I(Y).
\end{equation*}

We now prove the inequality $\mathbb E[q(V_1(R^X))]\leq d(X,G)$.
To this end, fix $G\in\mathcal I(Y)$ and put $Z=X-G$.
Since $K^X$ is predictable and $|K^X|\leq 1$, there exists a sequence $(K_n)_{n\in\mathbb N}$ in $\mathcal E_1$ such that $K_n\cdot Z\to K^X\cdot Z=V(R^X)$ in $\mathcal T_{\mathrm E}$.
Set $\Delta_n=(K_n\cdot Z-V(R^X))_1^*$.
Convergence in $\mathcal T_{\mathrm E}$ implies uniform convergence in probability, hence $\Delta_n\to0$ in probability.
As $V(R^X)$ is nonnegative and increasing, $0\le V_t(R^X)\le V_1(R^X)$ for every $t\in[0,1]$.
The reverse triangle inequality yields $\bigl||(K_n\cdot Z)_1|-V_1(R^X)\bigr|\leq|(K_n\cdot Z)_1-V_1(R^X)|\leq\Delta_n$.
By the definition of $\Delta_n$, the reverse triangle inequality further yields $V_t(R^X)-\Delta_n\le |(K_n\cdot Z)_t| \le V_t(R^X)+\Delta_n$ for every $t\in[0,1]$.
Taking the supremum over $t\in[0,1]$ and using that $V(R^X)$ is increasing yields $V_1(R^X)-\Delta_n\le (K_n\cdot Z)_1^*\le V_1(R^X)+\Delta_n$.
Consequently, $\bigl|(K_n\cdot Z)_1^*-V_1(R^X)\bigr|\le\Delta_n$.
Since $\Delta_n\to0$ in probability, both $|(K_n\cdot Z)_1|$ and $(K_n\cdot Z)_1^*$ converge in probability to $V_1(R^X)$.
By continuity of $q$, both $q(|(K_n\cdot Z)_1|)$ and $q((K_n\cdot Z)_1^*)$ converge in probability to $q(V_1(R^X))$.
Since $0\le q\le1$, both sequences are uniformly integrable and hence converge in $L^1$.
Consequently, $\mathbb E[q(V_1(R^X))]\leq d(X,G)$ for either metric.

Recall that $X-\Pi_BX=R^X$.
For every $H\in\mathcal E_1$ and $t\in[0,1]$, the bound $|H|\le1$ and $R^X_0=0$ imply $|(H\cdot R^X)_t| \le\int_{(0,t]}|H_s|\,\mathrm dV_s(R^X) \le V_t(R^X)\le V_1(R^X)$.
Taking the supremum over $t\in[0,1]$ yields $(H\cdot R^X)_1^*\le V_1(R^X)$, and in particular $|(H\cdot R^X)_1|\le V_1(R^X)$.
By monotonicity of $q$, $d_H(X,\Pi_B X)$ is bounded above by $\mathbb E[q(V_1(R^X))]$ for every $H\in\mathcal E_1$.
Taking the supremum over $H\in\mathcal E_1$ yields $d(X,\Pi_BX)\leq\mathbb E[q(V_1(R^X))]$.
Combining the preceding inequalities, we obtain
\begin{equation*}
d(X,\Pi_BX)\leq\mathbb E[q(V_1(R^X))]\leq\inf_{G\in\mathcal I(Y)}d(X,G)=\inf_{G\in\mathcal G(Y,\psi)}d(X,G)\leq d(X,\Pi_BX).
\end{equation*}
Hence all inequalities are equalities, which completes the proof.
\end{proof}

While Theorem~\ref{thm:density-best-approximation} yields density of $\mathcal G(Y,\psi)$ in $\mathcal I(Y)$, Proposition~\ref{prop:density-best-approximation} highlights that the best approximation error of $X\in\mathcal S$ depends on the total variation of the singular part $R^X=X-\Pi_BX$.
In fact, already for deterministic semimartingales, $\mathbb E[q(V_1(R^X))]$ can be strictly positive even when a sequence from $\mathcal G(Y,\psi)$ converges uniformly to $X$.
To see this, let $W$ be a Brownian motion with its completed natural filtration, take $Y_t=(t,W_t)$, and let $F$ be a continuous, nondecreasing function on $[0,1]$ satisfying $F(0)=0$ and $F(1)=1$ whose associated Lebesgue--Stieltjes measure is singular with respect to Lebesgue measure.
Examples include Cantor's ternary function \citep{cantor84puissance}, Minkowski's question-mark function \citep{minkowski05geometrie}, and Lebesgue's singular function \citep{kawamura11singular}; see also \citet{salem43singular}.

For $n\in\mathbb N$, set $t_{n,k}=k2^{-n}$ and $h_n=\sum_{k=0}^{2^n-1}2^n(F(t_{n,k+1})-F(t_{n,k})) \mathbf1_{(t_{n,k},t_{n,k+1}]}$.
Since constant functions belong to $\mathcal{NN}_t(\psi)$ for every $t$, we have $h_n\in\mathcal E(\psi)$, so that $F_n=(h_n,0)\cdot Y$ belongs to $\mathcal G(Y,\psi)$ and is the piecewise linear interpolant of $F$ at the dyadic rational points $t_{n,k}$.
As $F$ is uniformly continuous and nondecreasing on $[0,1]$, $\sup_{t\in[0,1]}|F_n(t)-F(t)| \le\max_{0\le k<2^n}(F(t_{n,k+1})-F(t_{n,k}))\to0$.
The process $Y$ satisfies the assumptions of Proposition~\ref{prop:density-best-approximation}, since $W$ has the predictable representation property and $\mathrm d\langle W\rangle=\mathrm dt$.
Moreover, $\mathrm dF$ is singular with respect to Lebesgue measure, hence $R^F=F$ and $\Pi_BF=0$, and Proposition~\ref{prop:density-best-approximation} together with $V_1(F)=F(1)-F(0)=1$ yields
\begin{equation*}
\inf_{G\in\mathcal G(Y,\psi)}d_{\mathrm E}^{(p)}(F,G)=\inf_{G\in\mathcal G(Y,\psi)}d_{\mathrm T}^{(p)}(F,G)=q_p(1)=2^{-1/p}>0,\qquad p\in[1,\infty],
\end{equation*}
while $\inf_{n\in\mathbb N} \|F-F_n\|_{\infty} = 0$.
For a related construction of continuous martingales with singular quadratic variation, see \citet[Example~2.9]{arandjelovic25importance}.

Finally, we return to the conditional approximation problem \eqref{eq:conditional-problem} under the initial enlargement $\mathbb G$ by $\sigma(C)$.
For $\mu$-almost every $c$, the $\PP^c$-completed natural filtration $\mathbb F^c$ of $O$ is right-continuous by assumption, and $X^c$ and $Y^c$ are semimartingales, as noted in Section~\ref{sec:problem}.
For each such $c$, Theorems~\ref{thm:countable-representation} and~\ref{thm:density-best-approximation} establish a countable representation of $d^c$ and density of $\mathcal G(Y^c,\psi)$ in $\mathcal I^c(Y^c)$, respectively.
Here $\mathcal I^c(Y^c)$ denotes the analogue of $\mathcal I(Y)$ under $(\mathbb P^c,\mathbb F^c)$.
These results apply separately under $\mathbb P^c$, whereas the conditional approximation problem involves a single generator whose coefficients depend measurably on $C$ and the observations of $O$.
In particular, choosing $g^c\in\mathcal I^c(Y^c)$ to approximate the infimum of $d^c(X^c,g)$ separately for $\mu$-almost every $c$ does not ensure that the processes $g^c$ arise from a single $\mathbb G$-adapted process $G$.
Nevertheless, Theorem~\ref{thm:disintegration} and Corollary~\ref{cor:disintegration} show that the metrics and optimal approximation errors under the enlarged filtration $\mathbb G$ disintegrate over the conditional probabilities $\mathbb P^c$.
For any $\mathbb G$-adapted c\`adl\`ag process $Z$, we denote by $Z^c$ a representative of $Z$ as in Lemma~\ref{lem:conditional-representatives} below, viewed under $\mathbb P^c$.

\begin{theorem}[Disintegration]\label{thm:disintegration}
For all $X,G\in\mathcal S^{\mathbb G}$, the processes $X^c$ and $G^c$ are semimartingales under $(\mathbb P^c,\mathbb F^c)$ for $\mu$-almost every $c$, and
\begin{equation*}
d^{\mathbb G}(X,G)=\int d^c(X^c,G^c)\,\mu(\mathrm dc).
\end{equation*}
\end{theorem}

We first establish several auxiliary results for the proof of \cref{thm:disintegration}.
Recall that $\mathcal G_t=\mathcal G_t^0\vee\sigma(\mathcal N_{\mathbb P})$.
Let $D=\mathbb Q\cap[0,1]$ and write $\mathbb E^c$ for expectation under $\mathbb P^c$.

To pass from the enlarged filtration $\mathbb G$ to the conditional filtrations $\mathbb F^c$, we first show that $C=c$, $\mathbb P^c$-almost surely, for $\mu$-almost every $c$.
To see this, recall that by the $\sigma(C)$-measurability of $\mathbf1_{\{C\leq a\}}$, $a \in \mathbb Q$,
\begin{equation*}
\mathbb P^{C}(C\leq a)=\mathbb E[\mathbf1_{\{C\leq a\}}\mid\sigma(C)]=\mathbf1_{\{C\leq a\}},\qquad \mathbb P\text{-a.s.}, \quad a\in\mathbb Q.
\end{equation*}
Since $C$ has distribution $\mu$ and $\mathbb Q$ is countable, the equalities $\mathbb P^c(C\leq a)=\mathbf1_{\{c\leq a\}}$ hold simultaneously for all $a\in\mathbb Q$ for $\mu$-almost every $c$.
For each such $c$, by the density of $\mathbb Q$ in $\mathbb R$,
\begin{equation*}
\{C\neq c\}=\{C<c\}\cup\{C>c\}=\bigcup_{\substack{a\in\mathbb Q\\a<c}}\{C\leq a\}\cup\bigcup_{\substack{a\in\mathbb Q\\a>c}}\{C>a\}.
\end{equation*}
Each event in the countable unions has $\mathbb P^c$-probability zero, and hence $\mathbb P^c(C=c)=1$.

Let $\xi$ be a real-valued $\mathcal G_t$-measurable random variable.
Since every event in $\mathcal G_t$ differs from an event in $\mathcal G_t^0$ by a $\mathbb P$-null set, there exists a $\mathcal G_t^0$-measurable random variable $\xi^0$ such that $\xi^0=\xi$, $\mathbb P$-almost surely.
By construction, the inverse images of sets in $\mathcal B(\mathbb R)\otimes\mathcal F_t^0$ under the map $\omega\mapsto(C(\omega),\omega)$ form the $\sigma$-field $\mathcal G_t^0$.
The factorization lemma \citep[Lemma~1.14]{kallenberg21foundations} implies that $\xi^0=f(C,\cdot)$ for some $\mathcal B(\mathbb R)\otimes\mathcal F_t^0$-measurable function $f:\mathbb R\times\Omega\to\mathbb R$.
For every $c\in\mathbb R$, the function $f(c,\cdot)$ is $\mathcal F_t^0$-measurable and agrees with $f(C,\cdot)$ on $\{C=c\}$.
In particular, $f(C,\cdot)=f(c,\cdot)$, $\mathbb P^c$-almost surely, whenever $\mathbb P^c(C=c)=1$.

We also need the following result, whose proof is deferred to Appendix~\ref{sec:auxiliary}:
\begin{lemma}\label{lem:conditional-representatives}
Let $Z$ be a real-valued c\`adl\`ag $\mathbb G$-adapted process.
There exists a process $\widetilde Z$ with c\`adl\`ag paths for every $\omega\in\Omega$, indistinguishable from $Z$ under $\mathbb P$, such that
\begin{enumerate}[(i)]
\item $\widetilde Z_t$ is $\mathcal G_1^0$-measurable for every $t\in[0,1]$;
\item $\widetilde Z$ is $\mathbb F^c$-adapted for $\mu$-almost every $c$.
\end{enumerate}
Moreover, any two such representatives satisfying (i) are indistinguishable under $\mathbb P^c$ for $\mu$-almost every $c$.
\end{lemma}

\begin{proof}[Proof of \cref{thm:disintegration}]
Fix $Z\in\mathcal S^{\mathbb G}$.
By Lemma~\ref{lem:conditional-representatives}, we may assume that $Z_t$ is $\mathcal G_1^0$-measurable for every $t\in[0,1]$ and that $Z$ is $\mathbb F^c$-adapted for $\mu$-almost every $c$.
For each such $c$, we write $Z^c$ for this process under $(\mathbb P^c,\mathbb F^c)$.

Let $\mathcal E_1^{\mathbb G}$ and $\mathcal E_1^c$ denote the classes of elementary predictable processes uniformly bounded by one with respect to $\mathbb G$ and $\mathbb F^c$, respectively.
Given $H\in\mathcal E_1^{\mathbb G}$, we may choose $\mathcal G_0^0$- and $\mathcal G_{t_i}^0$-measurable versions $f_\eta(C,\cdot)$ and $f_i(C,\cdot)$ of its coefficients $\eta$ and $\xi_i$, respectively, as above.
Although $f_\eta(C,\cdot)$ and $f_i(C,\cdot)$ are bounded by one $\mathbb P$-almost surely, the functions $f_\eta$ and $f_i$ need not be bounded by one on $\mathbb R\times\Omega$.
Truncating these functions to $[-1,1]$ yields a process $\mathbb{P}$-indistinguishable from $H$.
We henceforth use the truncated versions as the coefficients of $H$.
Let $H^c$ be the elementary process with coefficients $f_\eta(c,\cdot)$ and $f_i(c,\cdot)$ on the same partition as $H$.
Since $f_\eta(c,\cdot)$ and $f_i(c,\cdot)$ are $\mathcal F_0^0$- and $\mathcal F_{t_i}^0$-measurable, respectively, $\mathcal F_t^0\subseteq\mathcal F_t^c$ for every $t\in[0,1]$, and the coefficients are bounded by one, we have $H^c\in\mathcal E_1^c$.
By~\eqref{eq:elementary-integral}, $(H\cdot Z)_t$ is $\mathcal G_1^0$-measurable for every $t\in[0,1]$, and $H\cdot Z=H^c\cdot Z^c$ on $\{C=c\}$ for every $c$ for which $Z^c$ is defined.

For $r\in D$, let $\mathcal A_r^0$ be the countable algebra generated by the events $\{O_s\in B\}$ for $s\in D\cap[0,r]$ and $B$ in a fixed countable base for the topology of $E$.
Since this base generates $\mathcal B(E)$, we have $\sigma(\mathcal A_r^0)=\sigma(O_s:s\in D\cap[0,r])$.
By the right-continuity of $O$, for every $t<r$, $O_t$ is the limit of $O_s$ along $s\in D\cap[0,r]$ decreasing to $t$.
We thus have $\sigma(\mathcal A_r^0)=\mathcal F_r^0$.

Let $\mathcal B_r$ be the rational linear span of the indicators of the sets in $\mathcal A_r^0$.
Since $\mathcal A_r^0$ is countable, so is $\mathcal B_r$.
For every $c$, the sets $A\in\mathcal F_r^0$ whose indicators belong to the $L^2(\mathbb P^c)$-closure of $\mathcal B_r$ form a monotone class, since $\mathbf1_{A_n}\to\mathbf1_A$ in $L^2(\mathbb P^c)$ by dominated convergence whenever $A_n\uparrow A$ or $A_n\downarrow A$.
This class contains $\mathcal A_r^0$ and hence all of $\mathcal F_r^0$ by the monotone class theorem.
Since the $L^2(\mathbb P^c)$-closure of $\mathcal B_r$ is a real vector space, it contains every $\mathcal F_r^0$-measurable simple function.
As these functions are dense in $L^2(\mathcal F_r^0,\mathbb P^c)$, so is $\mathcal B_r$.
Since every $\mathcal F_r^c$-measurable random variable has an $\mathcal F_r^0$-measurable version under $\mathbb P^c$, $\mathcal B_r$ is also dense in $L^2(\mathcal F_r^c,\mathbb P^c)$.
Moreover, by construction, $(f\vee a)\wedge b$ belongs to $\mathcal B_r$ for every $f\in\mathcal B_r$ and rational $a\leq b$, and we define $\mathcal B_{r,1} = \{ f \in \mathcal B_r\, |\, |f|\leq 1\}$.

Since $D$ and $\mathcal B_r$, $r\in D$, are countable, the processes of the form~\eqref{eq:elementary} with $t_i\in D$, $\eta\in \mathcal B_{0,1}$, and $\xi_i\in \mathcal B_{t_i,1}$ form a countable class, which we enumerate as $(K_j)_{j\in\mathbb N}$.
Fix $c$ such that $Z^c$ is $\mathbb F^c$-adapted and $\mathbb F^c$ is right-continuous, and let $H\in\mathcal E_1^c$.
For every $r\in D$, the density of $\mathcal B_r$ in $L^2(\mathcal F_r^c,\mathbb P^c)$ implies that $\mathcal B_{r,1}$ is $L^2$-dense in $\{\xi\in L^\infty(\mathcal F_r^c,\mathbb P^c):\|\xi\|_\infty\leq1\}$.
Applying Lemma~\ref{lem:elementary-approximation} with $b=1$, we obtain a sequence $(H^n)_{n\in\mathbb N}$ in $\{K_j:j\in\mathbb N\}$ such that $H^n\cdot Z^c\to H\cdot Z^c$ uniformly on $[0,1]$, $\mathbb P^c$-almost surely.

We next reduce $d^c(Z^c, 0)$ to a countable supremum that is Borel-measurable in $c$.
Depending on the chosen metric $d$ with associated function $q=q_p$, set $\Phi(U)=q(A(U))$, where $A(U)=U_1^*$ or $A(U)=|U_1|$ according as $d=d_{\mathrm E}^{(p)}$ or $d=d_{\mathrm T}^{(p)}$.
Since $(K_j\cdot Z)_t$ is $\mathcal G_1^0$-measurable for every $t\in[0,1]$ and $(K_j\cdot Z)_1^*=\sup_{r\in D}|(K_j\cdot Z)_r|$, the random variable $\Phi(K_j\cdot Z)$ is $\mathcal G_1^0$-measurable.
Hence, by the defining measurability property of regular conditional probabilities, the functions $a_j(c)=\mathbb E^c[\Phi(K_j\cdot Z)]$ are Borel-measurable.
For every $c$ for which $Z^c$ is $\mathbb F^c$-adapted, we have $K_j\in\mathcal E_1^c$ and, since $Z$ and $Z^c$ coincide pointwise, $a_j(c)=\mathbb E^c[\Phi(K_j\cdot Z^c)]$ for every $j\in\mathbb N$.
By the uniform convergence of $H^n\cdot Z^c$ to $H\cdot Z^c$ and the continuity of $q$, we have $\Phi(H^n\cdot Z^c)\to\Phi(H\cdot Z^c)$, $\mathbb P^c$-almost surely.
Since $0\leq q\leq1$, dominated convergence yields
\begin{equation*}
\mathbb E^c[\Phi(H\cdot Z^c)]=\lim_{n\to\infty}\mathbb E^c[\Phi(H^n\cdot Z^c)]\leq\sup_{j\in\mathbb N}a_j(c).
\end{equation*}
Let $a(c)\coloneqq\sup_{j\in\mathbb N}a_j(c)$, which is Borel-measurable as the supremum of a countable family of Borel-measurable functions.
Taking the supremum over $H\in\mathcal E_1^c$ and recalling that $\{K_j:j\in\mathbb N\}\subseteq\mathcal E_1^c$, we obtain, for $\mu$-almost every $c$,
\begin{equation}\label{eq-disintegration-countable}
a(c)=\sup_{H\in\mathcal E_1^c}\mathbb E^c[\Phi(H\cdot Z^c)].
\end{equation}

For each $H\in\mathcal E_1^{\mathbb G}$, we have $H\cdot Z=H^c\cdot Z^c$ on $\{C=c\}$.
Moreover, since $\mathbb P^c(C=c)=1$ for $\mu$-almost every $c$, by disintegration we obtain $\mathbb E[\Phi(H\cdot Z)]=\int \mathbb E^c[\Phi(H\cdot Z)]\, \mu(\mathrm dc)=\int\mathbb E^c[\Phi(H^c\cdot Z^c)]\,\mu(\mathrm dc) \le \int a(c)\, \mu(\mathrm dc)$, where the last inequality follows from \eqref{eq-disintegration-countable} since $H^c\in\mathcal E_1^c$.
Taking the supremum over $H\in\mathcal E_1^{\mathbb G}$ yields $d^{\mathbb G}(Z,0)\leq\int a(c)\,\mu(\mathrm dc)$.

For the reverse inequality, let $j_n(c)$ be the smallest index attaining $\max_{1\leq j\leq n}a_j(c)$, so that $\{j_n=j\}=\{a_j=\max_{1\leq\ell\leq n}a_\ell\}\cap\bigcap_{\ell<j}\{a_\ell<a_j\}$ for $j=1,\ldots,n$.
The Borel-measurability of the functions $a_j$ implies that $j_n$ is Borel-measurable.
Let $K^{(n)}=\sum_{j=1}^n\mathbf1_{\{j_n(C)=j\}}K_j$.
Note that the events $\{j_n(C)=j\}$, $j=1,\ldots,n$, belong to $\sigma(C)\subseteq\mathcal G_0$ and form a partition of $\Omega$.
Moreover, the elementary predictable processes $K_1,\ldots,K_n$ can be represented on the common refinement of their partitions.
At each partition time $t_i$, the coefficients of these processes are $\mathcal F_{t_i}^0$-measurable.
Since $\mathcal F_{t_i}^0\subseteq\mathcal G_{t_i}$ and $\mathcal G_0\subseteq\mathcal G_{t_i}$, the corresponding coefficients of $K^{(n)}$ are $\mathcal G_{t_i}$-measurable and bounded by one.
Hence $K^{(n)}\in\mathcal E_1^{\mathbb G}$.
Since $K^{(n)}=K_{j_n(c)}$ on $\{C=c\}$ and $\mathbb P^c(C=c)=1$ for $\mu$-almost every $c$, we have $\mathbb E^c[\Phi(K^{(n)}\cdot Z)]=\max_{1\leq j\leq n}a_j(c)$ for $\mu$-almost every $c$.
Using $K^{(n)}\in\mathcal E_1^{\mathbb G}$, disintegration, and monotone convergence, we have
\begin{equation*}
d^{\mathbb G}(Z,0)\geq\mathbb E[\Phi(K^{(n)}\cdot Z)]=\int\max_{1\leq j\leq n}a_j(c)\,\mu(\mathrm dc) \to \int a(c)\,\mu(\mathrm dc),
\end{equation*}
which in turn implies the reverse inequality and hence
\begin{equation}\label{eq-disintegration-pasting}
d^{\mathbb G}(Z,0)=\int a(c)\,\mu(\mathrm dc).
\end{equation}

It remains to show that $Z^c$ is a semimartingale under $(\mathbb P^c,\mathbb F^c)$ for $\mu$-almost every $c$.
To this end, let $d=d_{\mathrm E}$ and put $b_n(c)=\sup_{j\in\mathbb N}\mathbb E^c[1\wedge n^{-1}(K_j\cdot Z)_1^*]$.
By the same argument as for $a$, each $b_n$ is Borel-measurable.
The functions $b_n$ decrease pointwise and take values in $[0,1]$.
By dominated convergence and \eqref{eq-disintegration-pasting} applied to $Z/n$,
\begin{equation*}
\int\lim_{n\to\infty}b_n(c)\,\mu(\mathrm dc) =\lim_{n\to\infty}\int b_n(c)\,\mu(\mathrm dc) =\lim_{n\to\infty}d_{\mathrm E}^{\mathbb G}(Z/n,0)=0.
\end{equation*}
The last equality follows from the continuity of scalar multiplication in the semimartingale topology since $Z\in\mathcal S^{\mathbb G}$.
Hence $b_n(c)\searrow0$ for $\mu$-almost every $c$.

Note that, for every $Z/n$, $n\in \mathbb N$, \eqref{eq-disintegration-countable} holds for $\mu$-almost every $c$.
However, since $\mathbb N$ is countable, we can find a set of $\mu$-measure zero such that outside of that set \eqref{eq-disintegration-countable} holds simultaneously for all $Z/n$, $n\in\mathbb N$, with $\Phi(U)=1\wedge U_1^*$.
Fix such a $c$ for which $b_n(c)\searrow0$ and $Z^c$ is adapted to the right-continuous filtration $\mathbb F^c$.
If $H\in\mathcal E_1^c$ and $\|H\|_\infty\leq1/n$, then $nH\in\mathcal E_1^c$.
Since $H\cdot Z^c=(nH)\cdot(Z^c/n)$, \eqref{eq-disintegration-countable} applied to $Z/n$ yields $\mathbb E^c[1\wedge(H\cdot Z^c)_1^*]\leq b_n(c)$.

Let $(H^m)_{m\in\mathbb N}$ be a sequence of elementary $\mathbb F^c$-predictable processes with $\|H^m\|_\infty\to0$.
For every $n\in\mathbb N$, there exists $M_n\in\mathbb N$ such that $\|H^m\|_\infty\leq1/n$ for all $m\geq M_n$.
Consequently,
\begin{equation*}
0 \le \limsup_{m\to\infty}\mathbb E^c[1\wedge(H^m\cdot Z^c)_1^*]\leq b_n(c).
\end{equation*}
Since $b_n(c)\searrow0$, it follows that $H^m\cdot Z^c\to0$ uniformly in $\mathbb P^c$-probability on $[0,1]$.
By the Bichteler--Dellacherie theorem \citep[Theorem~20.22]{kallenberg21foundations}, $Z^c$ is a semimartingale under $(\mathbb P^c,\mathbb F^c)$.
Returning to the originally chosen metric $d$, we have $a(c)=d^c(Z^c,0)$ for $\mu$-almost every $c$ by \eqref{eq-disintegration-countable}.
Hence, by \eqref{eq-disintegration-pasting},
\begin{equation*}
d^{\mathbb G}(Z,0)=\int d^c(Z^c,0)\,\mu(\mathrm dc).
\end{equation*}

Finally, take $Z=X-G$, choose representatives $\widetilde X$ and $\widetilde G$ of $X$ and $G$, respectively, as in Lemma~\ref{lem:conditional-representatives}, and denote the corresponding processes under $(\mathbb P^c,\mathbb F^c)$ by $X^c$ and $G^c$.
Since $\widetilde X-\widetilde G$ is a c\`adl\`ag representative of $Z$ and $\widetilde X_t-\widetilde G_t$ is $\mathcal G_1^0$-measurable for every $t\in[0,1]$, the uniqueness assertion of Lemma~\ref{lem:conditional-representatives} yields $Z^c=X^c-G^c$ up to $\mathbb P^c$-indistinguishability for $\mu$-almost every $c$.
By translation invariance and the preceding disintegration identity,
\begin{equation*}
d^{\mathbb G}(X,G)=d^{\mathbb G}(Z,0)=\int d^c(Z^c,0)\,\mu(\mathrm dc)=\int d^c(X^c,G^c)\,\mu(\mathrm dc).
\end{equation*}
\end{proof}

It is not immediate from Theorem~\ref{thm:disintegration} that the infimum of the average approximation error over $\mathcal G^C(Y,\psi)$ coincides with the average of the conditional infima over $\mathcal I^c(Y^c)$.
The following corollary, proved in Appendix~\ref{sec:auxiliary}, establishes this identity.
\begin{corollary}\label{cor:disintegration}
For every $X\in\mathcal S^{\mathbb G}$ and $Y\in(\mathcal S^{\mathbb G})^m$, optimal approximation over $\mathcal G^C(Y,\psi)$ commutes with disintegration in the sense that
\begin{equation*}
\inf_{G\in\mathcal G^C(Y,\psi)}d^{\mathbb G}(X,G)=\int v(c)\,\mu(\mathrm dc), \qquad v(c)\coloneqq\inf_{g\in\mathcal I^c(Y^c)}d^c(X^c,g).
\end{equation*}
\end{corollary}

To conclude this section, we give an example highlighting that $d=d_{\mathrm T}^{(p)}$, $p\in[1,\infty]$, can increase strictly under initial enlargement.
To see this, let $W$ be a standard Brownian motion on canonical Wiener space with its completed natural filtration $\mathbb F$, set $O=W$ and $C=W_1$, and enlarge $\mathbb F$ initially to $\mathbb G$.
Under $\mathbb G$, we have \citep[Eq.~(2.5)]{acciaio20causal}
\begin{equation*}
W_t=B_t+\int_0^t\frac{C-W_s}{1-s}\,\mathrm ds, \qquad t\in[0,1],
\end{equation*}
where $B$ is a $\mathbb G$-Brownian motion.
For the bounded $\mathbb G$-predictable process $H_t=\operatorname{sgn}(C-W_t)$, the martingale property of $H\cdot B$ and Tonelli's theorem yield
\begin{equation*}
\mathbb E[(H\cdot W)_1]=\int_0^1\frac{\mathbb E\bigl[|C-W_t|\bigr]}{1-t}\,\mathrm dt=2\sqrt{2/\pi}>1,
\end{equation*}
where we used the fact that $C-W_t\sim\mathcal N(0,1-t)$, so $\mathbb E[|C-W_t|]=\sqrt{2(1-t)/\pi}$ for $t<1$.

By contrast, for every $\mathbb F$-predictable process $K$ bounded by one, the Cauchy--Schwarz inequality and the It\^o isometry yield
\begin{equation*}
\bigl(\mathbb E[|(K\cdot W)_1|]\bigr)^2\leq\mathbb E[(K\cdot W)_1^2]=\mathbb E\biggl[\int_0^1 K_t^2\,\mathrm dt\biggr]\leq1.
\end{equation*}
As $q_p(r)\leq r$, we therefore have $d^{\mathbb F}(\varepsilon W,0)\leq\varepsilon$ for every $\varepsilon>0$.

Let $H^n$ be the elementary predictable process with coefficient $H_{i2^{-n}}$ on $(i2^{-n},(i+1)2^{-n}]$ and $H_0^n=0$.
Then $(H^n\cdot W)_1\to(H\cdot W)_1$ in $L^1(\mathbb P)$.
Indeed, for $t>0$, we have $H_t^n\to H_t$ on $\{C\neq W_t\}$ by continuity of $W$ and of $\operatorname{sgn}$ away from zero.
The convergence therefore holds $(\mathbb P\otimes\mathrm dt)$-almost everywhere, since by Tonelli's theorem $(\mathbb P\otimes\mathrm dt)\{(\omega,t):C(\omega)=W_t(\omega)\}=\int_0^1\mathbb P(C=W_t)\,\mathrm dt=0$.
Since $|H^n-H|\leq 2$, the It\^o isometry and dominated convergence yield
\begin{equation*}
\mathbb E\bigl[|((H^n-H)\cdot W)_1| \bigr] \leq \Bigl( \mathbb E \int_0^1 |H_t^n-H_t|^2\, \mathrm dt \Bigr)^{1/2} + \mathbb E \int_0^1 |H_t^n-H_t| \frac{|C-W_t|}{1-t}\, \mathrm dt \to 0.
\end{equation*}
As $H^n\in\mathcal E_1^{\mathbb G}$ and $q_p$ is bounded and continuous, $d^{\mathbb G}(\varepsilon W,0)\geq\lim_{n\to\infty}\mathbb E[q_p(\varepsilon|(H^n\cdot W)_1|)]=\mathbb E[q_p(\varepsilon|(H\cdot W)_1|)]$.
Since $q_p$ is nonnegative and $q_p(\varepsilon r)/\varepsilon\to r$ as $\varepsilon\searrow0$ for every $r\geq0$, Fatou's lemma yields
\begin{equation*}
\liminf_{\varepsilon\searrow0}\frac{d^{\mathbb G}(\varepsilon W,0)}{\varepsilon}\geq\liminf_{\varepsilon\searrow0}\mathbb E\biggl[\frac{q_p(\varepsilon|(H\cdot W)_1|)}{\varepsilon}\biggr]\geq\mathbb E[|(H\cdot W)_1|]\geq\mathbb E[(H\cdot W)_1]=2\sqrt{2/\pi}>1.
\end{equation*}
Consequently, for all sufficiently small $\varepsilon>0$,
\begin{equation*}
d^{\mathbb F}(\varepsilon W,0)\leq\varepsilon<d^{\mathbb G}(\varepsilon W,0).
\end{equation*}
In this example, $\mathbb P(W_1=c)=0$ whereas $\mathbb P^c(W_1=c)=1$ for $\mu$-almost every $c$.
Thus $\mathbb P^c$ and $\mathbb P$ are mutually singular on $\mathcal G_1^0$ for $\mu$-almost every $c$, illustrating that the disintegration results do not require absolute continuity of the conditional probability measures with respect to $\mathbb P$.

\section{Numerical illustrations}\label{sec:simulation-study}
We now turn to numerical illustrations.
In the examples considered below, we choose the driving semimartingale $Y$ so that the approximation error can be made arbitrarily small over $\mathcal G(Y,\psi)$ in the unconditional case and over $\mathcal G^C(Y,\psi)$ in the conditional case.
For the unconditional problem, we are interested in how the approximation error varies with the information on which the generator coefficients are allowed to depend.
To isolate the effect of initial enlargement of the filtration on the approximation errors, we then consider the conditional setting without modifying the generators obtained in the unconditional case first.
In a second step, we investigate to what extent the average conditional approximation error can be reduced by allowing the generator coefficients to depend additionally on the conditioning variable.

\subsection{Approximation under the original filtration}\label{subsec:unconditional-case}
Let $W=(W^1,W^2)^\top$ be a standard two-dimensional Brownian motion and set $O=W$, so that $\mathbb F$ is the completed natural filtration of $W$.
We define the instantaneous variance process $v$ by $v_t=\xi_0\exp(\eta Z_t-\frac{\eta^2}{2}(1-e^{-2\kappa t}))$, where $Z$ is the Ornstein--Uhlenbeck process satisfying $\mathrm{d}Z_t=-\kappa Z_t\,\mathrm{d}t+\sqrt{2\kappa}\,\mathrm{d}W_t^1$ with initial condition $Z_0=0$.
For $u=(\rho,\sqrt{1-\rho^2})^\top$ and $B=u^\top W$, we assume the semimartingale $X$ to satisfy
\begin{equation*}
\mathrm{d}X_t=(\mu+\alpha Z_t)\,\mathrm{d}t+\sqrt{v_t}\,\mathrm{d}B_t,\quad X_0=0.
\end{equation*}
In practice, $X$ may represent the log-price of a financial asset with stochastic variance $v$.
Throughout the numerical illustrations, we set $\kappa=3$, $\xi_0=0.04$, $\eta=1$, $\mu=0.03$, $\alpha=0.10$ and $\rho=-1/\sqrt{2}$.
Taking $Y_t=(t,W_t^1,W_t^2)^\top$ as the driving semimartingale, we obtain from Theorem~\ref{thm:density-best-approximation} that $\inf_{G\in\mathcal G(Y,\psi)}d(X,G)=0$, since $X\in\mathcal I(Y)$.

To treat the approximation problem numerically, we take the equidistant partition $t_i=i\delta$, $i=0,\ldots,n$, of $[0,1]$ with $n=52$ and $\delta=1/n$, and, writing $\zeta_i=(W_{t_{i+1}}-W_{t_i})/\sqrt{\delta}$, approximate $Z_{t_i}$ by $\bar Z_i$ given recursively by $\bar Z_{i+1}=e^{-\kappa\delta}\bar Z_i+\sqrt{1-e^{-2\kappa\delta}}\zeta_i^1$ with $\bar Z_0=0$.
Setting $b_i^\star=\mu+\alpha\bar Z_i$ and $\sigma_i^\star=\sqrt{\xi_0}\exp(\frac{\eta}{2}\bar Z_i-\frac{\eta^2}{4}(1-e^{-2\kappa t_i}))u$, we henceforth let $X$ denote the stochastic integral with respect to $Y$ whose integrand equals $(b_i^\star,(\sigma_i^\star)^\top)^\top$ on $(t_i,t_{i+1}]$.
For the construction of the generators $G^\theta=\xi^\theta + V^\theta\cdot Y$, we take a neural network $g^\theta$ with one hidden layer of $64$ units, activation function $\tanh$ and an affine output layer, and let the elementary predictable integrand $V^\theta$ equal $(b_i^\theta,(\sigma_i^\theta)^\top)^\top=g^\theta(x_i)$ on $(t_i,t_{i+1}]$ for $\mathcal F_{t_i}$-measurable inputs $x_i$, with $V_0^\theta=0$.
Since $X_0=0$, we take $\xi^\theta=0$.
Irrespective of the choice of the generator inputs $x_i$, we consider discriminators $H^\vartheta$ with $H_0^\vartheta=0$ and $H_t^\vartheta=f^\vartheta(y_i)$ for $t\in(t_i,t_{i+1}]$, where $y_i$ comprises $t_i$ and the standardized increments $\zeta_0,\ldots,\zeta_{i-1}$ and is padded with zeros to dimension $2n+1$, and $f^\vartheta$ has the same hidden-layer architecture as $g^\theta$ and a scalar output with activation function $\tanh$.
With $d=d_{\mathrm T}^{(2)}$ and $\Delta U_i=U_{t_{i+1}}-U_{t_i}$, we use simultaneous stochastic gradient updates in $(\theta,\vartheta)$ with the Adam optimizer \citep{kingma15adam} to seek an approximate solution of the problem
\begin{equation*}
\inf_\theta\sup_\vartheta\mathbb E\biggl[q_2\biggl(\biggl|\sum_{i=0}^{n-1}f^\vartheta(y_i)(\Delta X_i-\Delta G_i^\theta)\biggr|\biggr)\biggr].
\end{equation*}
For each generator-discriminator pair, we perform $100{,}000$ simultaneous updates, using independent batches of $512$ sample paths and learning rates of $5\times10^{-4}$ and $10^{-3}$ for the generator $G^\theta$ and discriminator $H^\vartheta$, respectively.

To vary the information on which the generator coefficients depend, we consider four cases I--IV, in which $x_i$ comprises $t_i$ and, respectively, no further entries, the current observation $W_{t_i}$, the standardized increments of $B$ up to time $t_i$, and the standardized increments of $W$ up to time $t_i$.
We denote the generator obtained in case $r$ by $G_r^{\mathbb F}$ and note that cases II and III are intermediate between cases I and IV in terms of the information available at $t_i$, without either containing the information of the other for $i\geq 2$.
For each of the resulting generators, we consider the approximation errors $D_T=d(X,G_r^{\mathbb F})$ and $D_U=\mathbb E[q_2(\max_{0\leq i\leq n}|(X-G_r^{\mathbb F})_{t_i}|)]$, the latter pertaining to uniform approximation.
In addition, writing $X-G_r^{\mathbb F}=M_r^{\mathbb F}+A_r^{\mathbb F}$ for the canonical decomposition under $\mathbb F$, we consider the approximation errors
\begin{equation*}
D_M=\bigl(\mathbb E[\langle M_r^{\mathbb F}\rangle_1]\bigr)^{1/2}
\qquad\text{and}\qquad
D_V=\mathbb E[V_1(A_r^{\mathbb F})]
\end{equation*}
associated with its local martingale and finite-variation parts, respectively.
The values reported for $D_T$ are estimates of $d_{H_r}(X,G_r^{\mathbb F})$ obtained by Monte Carlo simulation, with $H_r\in\mathcal E_1$ chosen by numerical maximization of the corresponding sample mean on an independent sample.

\begin{table}[tbp]
\centering
\setcapwidth[c]{0.4\textwidth}
\caption{Approximation errors under the Brownian filtration $\mathbb F$.}
\begin{threeparttable}
\label{tab:unconditional-approximation}
\begin{tabular}{@{}ccccc@{}}
\toprule
$r$ & $D_T$ & $D_U$ & $D_M$ & $D_V$ \\
\midrule
I   & 0.109 & 0.102 & 0.086 & 0.071 \\
II  & 0.046 & 0.044 & 0.040 & 0.029 \\
III & 0.081 & 0.075 & 0.064 & 0.050 \\
IV  & 0.002 & 0.001 & 0.003 & 0.001 \\
\bottomrule
\end{tabular}
\end{threeparttable}
\end{table}
As can be seen from \Cref{tab:unconditional-approximation}, the approximation errors reported in case IV are considerably smaller than their counterparts in the other three cases, and in each instance the error in case II is smaller than that in case III, which in turn is smaller than that in case I.
The comparatively small errors in case IV are to be expected, since the increments of $W$ contained in $x_i$ determine $\bar Z_i$ and hence both $b_i^\star$ and $\sigma_i^\star$.
By contrast, the information available about $\bar Z_i$ is restricted in different ways in cases II and III, the former providing only the sum $W_{t_i}^1$ of the increments of $W^1$ up to $t_i$ and the latter only their linear combinations with the corresponding increments of $W^2$.
The results thus suggest that, for the chosen model parameters, the information about $\bar Z_i$ conveyed by $W_{t_i}^1$ is more valuable for the approximation of $X$ than that conveyed by the individual increments of $B$ up to $t_i$.

\begin{figure}[!tbp]
\centering
\includegraphics[width=.9\linewidth]{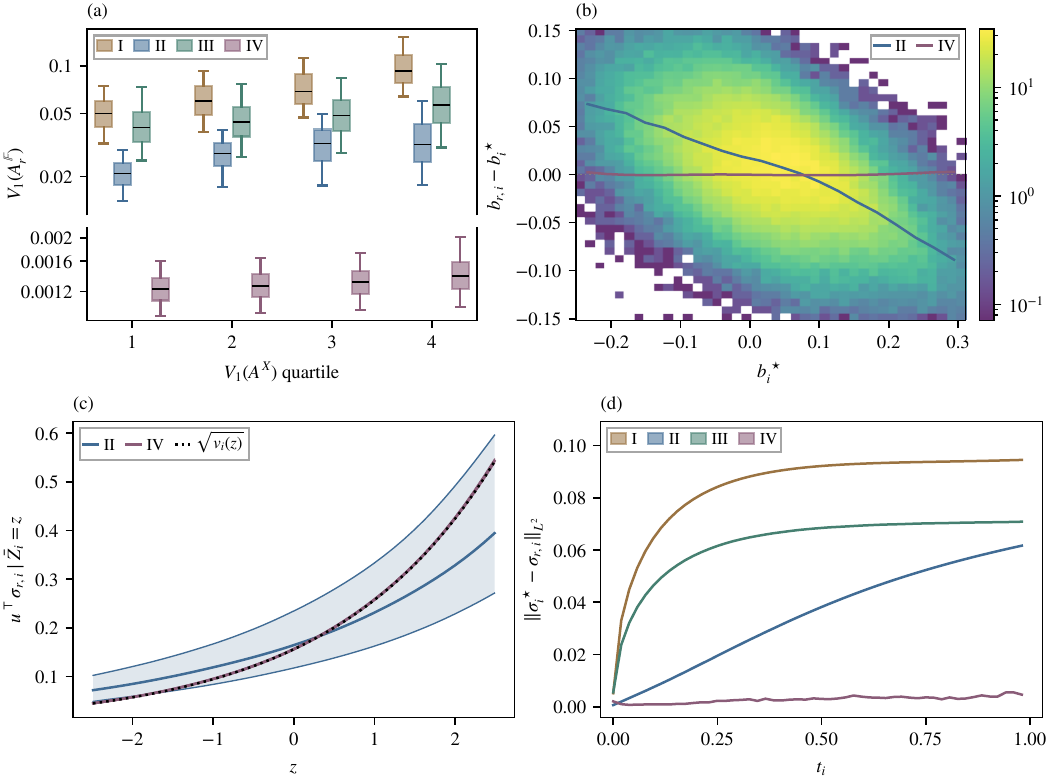}
\caption{Approximation under the Brownian filtration $\mathbb F$.}
\label{fig:unconditional-approximation}
\end{figure}
To refine the comparison based on $D_V$, we group the simulated paths according to the empirical quartiles of $V_1(A^X)$, where $A^X$ denotes the finite-variation part of $X$, and observe from panel (a) of \Cref{fig:unconditional-approximation} that the medians of $V_1(A_r^{\mathbb F})$ tend to increase across the groups in all four cases, whereas in each group the $95$th percentile in case IV lies below the $5$th percentiles in the other three cases.
Turning to the drift coefficients $b_{r,i}$ of the generators themselves, we see from panel (b) that, at $t_i=3/4$, the empirical medians of $b_{r,i}-b_i^\star$, computed within bins of $b_i^\star$, are positive for small and negative for large values of $b_i^\star$ in case II, whereas in case IV they remain close to zero.
A similar tendency to overestimate small and underestimate large coefficient values is apparent in panel (c) from the conditional medians of $u^\top\sigma_{r,i}$ given $\bar Z_i=z$ estimated at $t_i = 3/4$ in case II, while in case IV the estimated medians are close to the corresponding values of $u^\top\sigma_i^\star$ and the intervals between the $5$th and $95$th percentiles are considerably narrower.
Recalling that $D_M^2=\delta\sum_{i=0}^{n-1}\|\sigma_i^\star-\sigma_{r,i}\|_{L^2}^2$, we see from panel (d) that the estimates of $\|\sigma_i^\star-\sigma_{r,i}\|_{L^2}$ in cases I and III increase rapidly before gradually stabilizing, whereas those in case II generally increase more gradually and approach those in case III towards the end of the interval.

\subsection{Approximation under initial enlargement}\label{subsec:conditional-case}
For the conditional approximation problem, we suppose that the Brownian motion $W$ is defined on $[0,T^\star]$ with $T^\star=4/3$, set $C=W_{T^\star}^1/\sqrt{T^\star}\sim\mathcal N(0,1)$, and let $\mathbb G$ denote the initial enlargement of $\mathbb F$ by $\sigma(C)$ on $[0,1]$.
Conditionally on $C=c$, the first component of $W$ on $[0,1]$ is distributed as the restriction of a Brownian bridge from $0$ to $\sqrt{T^\star}c$ over $[0,T^\star]$, while the second component retains its distribution and its independence of the first.
In particular, under the enlarged filtration $\mathbb G$, the canonical decomposition of $W^1$ is given by \citep[see][Equation~(2.5)]{acciaio20causal}
\begin{equation*}
\mathrm{d}W_t^1=\mathrm{d}\widehat W_t^1+\beta_t(C)\,\mathrm{d}t,\qquad \beta_t(c)=\frac{\sqrt{T^\star}c-W_t^1}{T^\star-t},
\end{equation*}
where $\widehat W=(\widehat W^1,W^2)^\top$ is a standard two-dimensional $\mathbb G$-Brownian motion.
Retaining the processes $X$ and $Y$ from the unconditional case, we obtain from Corollary~\ref{cor:disintegration} that $\inf_{G\in\mathcal G^C(Y,\psi)}d^{\mathbb G}(X,G)=0$, since $X^c\in\mathcal I^c(Y^c)$ for almost every $c$.

Since by Theorem~\ref{thm:disintegration} the average conditional approximation error coincides with the approximation error under $\mathbb G$, we may work with samples from the joint distribution of $(\zeta_0,\ldots,\zeta_{n-1},C)$, which we obtain by simulating the standardized increments $\zeta_i$ as in the unconditional case and setting $C=(W_1^1+\sqrt{T^\star-1}U)/\sqrt{T^\star}$ with $U\sim\mathcal N(0,1)$ independent of $\mathcal F_1$.
Using these samples, we proceed as in the unconditional case, except that in each of cases I--IV we supplement both $x_i$ and $y_i$ with $C$, and denote the resulting generator in case $r$ by $G_r^{\mathbb G}$.
For either choice of generator $G\in\{G_r^{\mathbb F},G_r^{\mathbb G}\}$, we now take $D_T=d^{\mathbb G}(X,G)$ and define $D_U$, $D_M$ and $D_V$ as before, with the canonical decomposition of $X-G$ taken under $\mathbb G$ and $D_T$ again estimated using discriminators in $\mathcal E_1^{\mathbb G}$.
With $(b_i,\sigma_i^\top)^\top$ denoting the integrand of $G$ with respect to $Y$ on $(t_i,t_{i+1}]$, the canonical decomposition $X-G=M^{\mathbb G}+A^{\mathbb G}$ under $\mathbb G$ is given on each such interval by
\begin{equation*}
\mathrm{d}M_t^{\mathbb G}=(\sigma_i^\star-\sigma_i)^\top\,\mathrm{d}\widehat W_t,\qquad
\mathrm{d}A_t^{\mathbb G}=\bigl(b_i^\star-b_i+(\sigma_i^{\star,1}-\sigma_i^1)\beta_t(C)\bigr)\,\mathrm{d}t.
\end{equation*}
Since for $G=G_r^{\mathbb F}$ the local martingale parts of $X-G$ under $\mathbb F$ and $\mathbb G$ have the same predictable quadratic variation, $D_M$ remains unchanged.
The same holds for $D_U$, since it depends only on the distribution of $((X-G)_{t_i})_{i=0}^n$.

\begin{table}[tbp]
\centering
\setcapwidth[c]{0.75\textwidth}
\caption{Approximation errors under the initially enlarged filtration $\mathbb G$.}
\begin{threeparttable}
\label{tab:conditional-approximation}
\begin{tabular}{@{}ccccccc@{}}
\toprule
& \multicolumn{4}{c}{$G_r^{\mathbb G}$}
& \multicolumn{2}{c}{$G_r^{\mathbb F}$} \\
\cmidrule(lr){2-5}
\cmidrule(l){6-7}
$r$ & $D_T$ & $D_U$ & $D_M$ & $D_V$ & $D_T$ & $D_V$ \\
\midrule
I   & 0.091 & 0.089 & 0.075 & 0.059 & 0.111 & 0.078 \\
II  & 0.050 & 0.045 & 0.040 & 0.036 & 0.047 & 0.033 \\
III & 0.075 & 0.072 & 0.061 & 0.049 & 0.083 & 0.056 \\
IV  & 0.001 & 0.001 & 0.003 & 0.001 & 0.002 & 0.002 \\
\bottomrule
\end{tabular}
\end{threeparttable}
\end{table}
Comparing \Cref{tab:unconditional-approximation,tab:conditional-approximation} before rounding shows that for each generator $G_r^{\mathbb F}$ the estimates of both $D_T$ and $D_V$ increase upon initial enlargement, the former increase being consistent with the inclusion $\mathcal E_1\subseteq\mathcal E_1^{\mathbb G}$.
Under $\mathbb G$, case II is exceptional in that none of the estimated approximation errors for $G_r^{\mathbb G}$ is smaller than the corresponding error for $G_r^{\mathbb F}$, whereas in each of the other three cases all four are, though the absolute differences in case IV are modest.
The reductions in cases I and III may be understood in light of the fact that, with $x_i$ as in the unconditional case, $\operatorname{Cov}(\zeta_j^1,C\mid x_i)$ equals $\sqrt{\delta/T^\star}$ and $(1-\rho^2)\sqrt{\delta/T^\star}$, respectively, for $j<i$, so that $C$ conveys additional information about $\bar Z_i$  for $i>0$ and hence about both $b_i^\star$ and $\sigma_i^\star$.
By contrast, conditioning additionally on $C$ leaves the conditional distribution of $\bar Z_i$ given $x_i$ unchanged in case II, since $x_i$ contains $W_{t_i}$ and $\sqrt{T^\star}C-W_{t_i}^1=W_{T^\star}^1-W_{t_i}^1$ is independent of $\mathcal F_{t_i}$, as well as in case IV, where $\bar Z_i$ itself is determined by $x_i$.
In particular, since both $b_i^\star$ and $\sigma_i^\star$ are functions of $x_i$ alone in case IV, the modest reductions observed in this case cannot be attributed to additional information about these coefficients and may instead reflect differences in the optimization problems and their numerical solution.

\begin{figure}[!tbp]
\centering
\includegraphics[width=.9\linewidth]{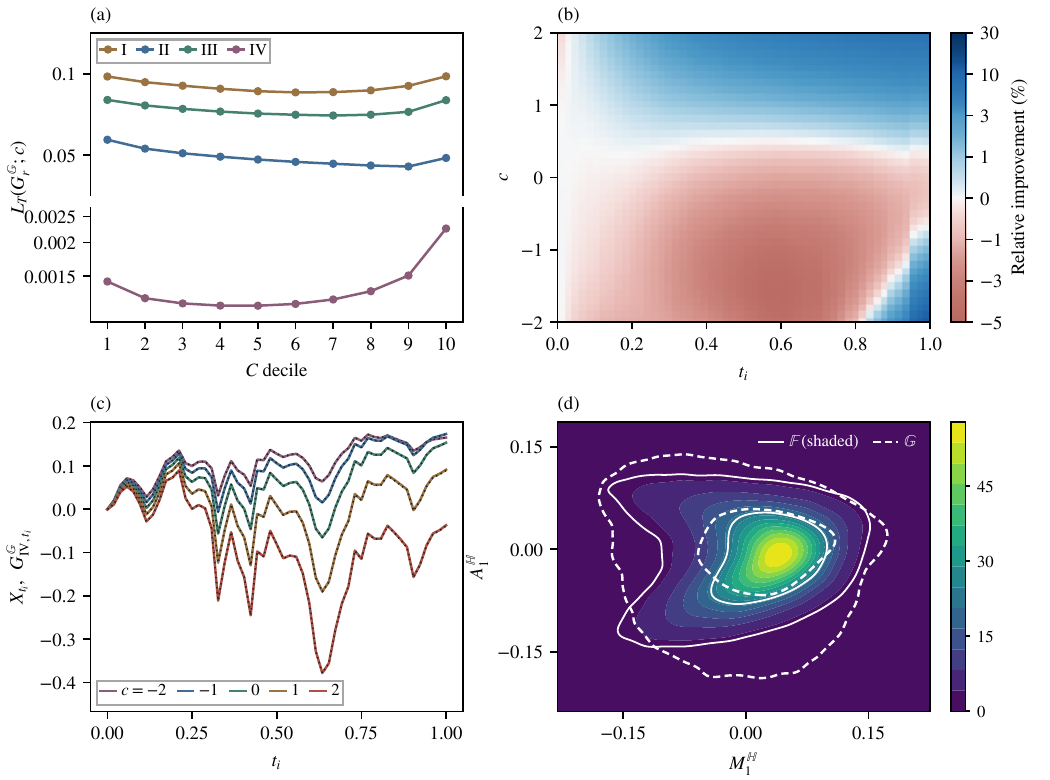}
\caption{Approximation under the initially enlarged filtration $\mathbb G$.}
\label{fig:conditional-approximation}
\end{figure}
For a more detailed comparison of the generators $G_r^{\mathbb G}$ in terms of $D_T$, we retain for each $r$ the discriminator $H_r\in\mathcal E_1^{\mathbb G}$ used to obtain the corresponding estimate of $D_T$ and consider the conditional expectations $L_T(G_r^{\mathbb G};c)=\mathbb E^c[q_2(|(H_r\cdot(X-G_r^{\mathbb G}))_1|)]$ as functions of $c$.
Grouping the conditioning values by the decile intervals of $C$, we see from the medians of the corresponding estimates in panel (a) of \Cref{fig:conditional-approximation} that the ordering of the reported values of $D_T$ is preserved in each interval and that in all four cases the medians in both outermost intervals exceed those in either of the two central intervals.
To refine the comparison based on $D_M$ in case III, we consider the difference $\mathbb E^c[|\sigma_i^\star-\sigma_{\mathrm{III},i}^{\mathbb F}|^2-|\sigma_i^\star-\sigma_{\mathrm{III},i}^{\mathbb G}|^2]$ between the conditional mean squared errors of the respective diffusion coefficients and observe from panel (b) that, when expressed as a percentage of $\mathbb E^c[|\sigma_i^\star|^2]$, its estimates attain their largest values at later times for large absolute values of $c$.
Despite the reduction in $D_M$, the estimated difference is negative over a substantial part of the region displayed.
Turning from the diffusion coefficients to the processes themselves, we see from panel (c) that $G_{\mathrm{IV}}^{\mathbb G}$ closely approximates each of the realizations of $X$ (dotted) obtained for $c\in\{-2,-1,0,1,2\}$ from a common Gaussian draw, despite the considerable variation in these realizations across the conditioning values.
Finally, writing $X-G_{\mathrm I}^{\mathbb F}=M^{\mathbb H}+A^{\mathbb H}$ for the canonical decomposition under $\mathbb H\in\{\mathbb F,\mathbb G\}$, we see from the estimated $50\%$ and $90\%$ highest-density contours of $(M_1^{\mathbb H},A_1^{\mathbb H})$ in panel (d) that, despite the close agreement between the inner contours, the increase in $D_V$ upon initial enlargement is accompanied by a widening of the outer contour along the $A_1$-axis.

\section{Conclusion}\label{sec:conclusion}
In this paper, we have developed \'Emery GANs for approximating semimartingales on a filtered probability space, using stochastic integration both to construct generators and to measure discrepancies between processes through two families of metrics inducing the semimartingale topology, one based solely on terminal values of stochastic integrals.
We have shown that a single sequence of elementary predictable discriminators with coefficients represented by neural networks suffices to represent all these metrics.
Similarly, a single sequence of neural networks suffices to construct a dense family of generators in the corresponding space of stochastic integrals, irrespective of the choice of the driving semimartingale.
Under additional assumptions on the driving semimartingale, there exists a canonical linear projection onto the corresponding space of stochastic integrals that is optimal for all the metrics considered, with the irreducible approximation error determined by the total variation of the difference between a semimartingale and its projection.
For the conditional approximation problem, we have shown that both distances and optimal approximation errors under initial enlargement of the filtration coincide with the averages of their conditional counterparts.
Our numerical illustrations show how the approximation error depends both on the filtration with respect to which it is measured and on the information on which the generator coefficients are allowed to depend.

Modelling semimartingales via \'Emery GANs typically relies on the availability of joint samples of the semimartingale to be approximated, the driving semimartingale, the observation process and, in the conditional case, the conditioning variable.
In the absence of such samples, one may investigate how the processes can be realized jointly on a filtered probability space in a manner consistent with the underlying flow of information and their semimartingale properties.
A related question is under what conditions on the driving semimartingale best approximations in the corresponding space of stochastic integrals exist and how they can be characterized.
Another problem, suggested by our numerical illustrations, is to characterize the closure of the generator family and the corresponding irreducible approximation error when the generator coefficients are allowed to depend on less information than is available to the discriminators.
Finally, it would be of interest to extend the conditional approximation problem beyond initial enlargement of the filtration and to investigate whether analogous disintegration formulas can be established when additional information is revealed progressively.

\bibliographystyle{abbrvnat}
\bibliography{egan-main}

\begin{thebibliography}{58}
\providecommand{\natexlab}[1]{#1}
\providecommand{\url}[1]{\texttt{#1}}
\expandafter\ifx\csname urlstyle\endcsname\relax
  \providecommand{\doi}[1]{doi: #1}\else
  \providecommand{\doi}{doi: \begingroup \urlstyle{rm}\Url}\fi

\bibitem[Acciaio et~al.(2020)Acciaio, Backhoff-Veraguas, and Zalashko]{acciaio20causal}
B.~Acciaio, J.~D. Backhoff-Veraguas, and A.~Zalashko.
\newblock Causal optimal transport and its links to enlargement of filtrations and continuous-time stochastic optimization.
\newblock \emph{Stochastic Processes and their Applications}, 130:\penalty0 2918--2953, 2020.

\bibitem[Acciaio et~al.(2026)Acciaio, Eckstein, and Hou]{acciaio26variational}
B.~Acciaio, S.~Eckstein, and S.~Hou.
\newblock {Time-Causal VAE}: {Robust} financial time series generator.
\newblock \emph{SIAM Journal on Financial Mathematics}, 17:\penalty0 245--279, 2026.

\bibitem[Arandjelovi\'{c} and Schmock(2026)]{arandjelovic26algorithmic}
A.~Arandjelovi\'{c} and U.~Schmock.
\newblock Algorithmic trading and stochastic integration.
\newblock \newline arXiv:2609.31578, 2026.

\bibitem[Arandjelovi\'{c} et~al.(2025)Arandjelovi\'{c}, Rheinl{\"a}nder, and Shevchenko]{arandjelovic25importance}
A.~Arandjelovi\'{c}, T.~Rheinl{\"a}nder, and P.~V. Shevchenko.
\newblock Importance sampling for option pricing with feedforward neural networks.
\newblock \emph{Finance and Stochastics}, 29:\penalty0 97--141, 2025.

\bibitem[Arandjelovi\'{c} et~al.(2026)Arandjelovi\'{c}, Shevchenko, and Tzougas]{arandjelovic26posterior}
A.~Arandjelovi\'{c}, P.~V. Shevchenko, and G.~Tzougas.
\newblock On the approximation of posterior laws in compound loss models by conditional {Wasserstein} {GANs}.
\newblock arXiv:2608.27229, 2026.

\bibitem[Arjovsky et~al.(2017)Arjovsky, Chintala, and Bottou]{arjovsky17wasserstein}
M.~Arjovsky, S.~Chintala, and L.~Bottou.
\newblock {Wasserstein} generative adversarial networks.
\newblock In \emph{Proceedings of the 34th International Conference on Machine Learning}, pages 214--223, 2017.

\bibitem[Backhoff-Veraguas et~al.(2020)Backhoff-Veraguas, Bartl, Beiglb{\"o}ck, and Eder]{backhoffveraguas20adapted}
J.~Backhoff-Veraguas, D.~Bartl, M.~Beiglb{\"o}ck, and M.~Eder.
\newblock Adapted {Wasserstein} distances and stability in mathematical finance.
\newblock \emph{Finance and Stochastics}, 24:\penalty0 601--632, 2020.

\bibitem[Backhoff-Veraguas et~al.(2025)Backhoff-Veraguas, K{\"a}llblad, and Robinson]{backhoffveraguas25adapted}
J.~Backhoff-Veraguas, S.~K{\"a}llblad, and B.~A. Robinson.
\newblock Adapted {Wasserstein} distance between the laws of {SDEs}.
\newblock \emph{Stochastic Processes and their Applications}, 189:\penalty0 104689, 2025.

\bibitem[Bartl et~al.(2025)Bartl, Beiglb{\"o}ck, Pammer, Schrott, and Zhang]{bartl25wasserstein}
D.~Bartl, M.~Beiglb{\"o}ck, G.~Pammer, S.~Schrott, and X.~Zhang.
\newblock The {Wasserstein} space of stochastic processes in continuous time.
\newblock arXiv:2501.14135, 2025.

\bibitem[Baudoin(2002)]{baudoin02conditioned}
F.~Baudoin.
\newblock Conditioned stochastic differential equations: theory, examples and application to finance.
\newblock \emph{Stochastic Processes and their Applications}, 100:\penalty0 109--145, 2002.

\bibitem[Beiglb{\"o}ck and Siorpaes(2015)]{beiglboeck15pathwise}
M.~Beiglb{\"o}ck and P.~Siorpaes.
\newblock Pathwise versions of the {Burkholder--Davis--Gundy} inequality.
\newblock \emph{Bernoulli}, 21:\penalty0 360--373, 2015.

\bibitem[Billingsley(1995)]{billingsley95probability}
P.~Billingsley.
\newblock \emph{Probability and Measure}.
\newblock John Wiley \& Sons, 3rd edition, 1995.

\bibitem[Brunick and Shreve(2013)]{brunick13mimicking}
G.~Brunick and S.~Shreve.
\newblock Mimicking an {It{\^o}} process by a solution of a stochastic differential equation.
\newblock \emph{The Annals of Applied Probability}, 23:\penalty0 1584--1628, 2013.

\bibitem[Cantor(1884)]{cantor84puissance}
G.~Cantor.
\newblock De la puissance des ensembles parfaits de points: {Extrait} d'une lettre adress{\'e}e {\`a} l'{\'e}diteur.
\newblock \emph{Acta Mathematica}, 4:\penalty0 381--392, 1884.

\bibitem[Chemseddine et~al.(2025)Chemseddine, Hagemann, Steidl, and Wald]{chemseddine25conditional}
J.~Chemseddine, P.~Hagemann, G.~Steidl, and C.~Wald.
\newblock Conditional {Wasserstein} distances with applications in {Bayesian} {OT} flow matching.
\newblock \emph{Journal of Machine Learning Research}, 26\penalty0 (141):\penalty0 1--47, 2025.

\bibitem[Cohen and Elliott(2015)]{cohen15calculus}
S.~N. Cohen and R.~J. Elliott.
\newblock \emph{Stochastic Calculus and Applications}.
\newblock Birkh{\"a}user, 2nd edition, 2015.

\bibitem[Cont et~al.(2026)Cont, Cucuringu, Xu, and Zhang]{cont26tail}
R.~Cont, M.~Cucuringu, R.~Xu, and C.~Zhang.
\newblock {Tail-GAN}: {Learning} to simulate tail risk scenarios.
\newblock \emph{Management Science}, 72:\penalty0 2917--2936, 2026.

\bibitem[Cuchiero et~al.(2025)Cuchiero, Primavera, and Svaluto-Ferro]{cuchiero25universal}
C.~Cuchiero, F.~Primavera, and S.~Svaluto-Ferro.
\newblock Universal approximation theorems for continuous functions of c{\`a}dl{\`a}g paths and {L{\'e}vy}-type signature models.
\newblock \emph{Finance and Stochastics}, 29:\penalty0 289--342, 2025.

\bibitem[Cybenko(1989)]{cybenko89approximation}
G.~Cybenko.
\newblock Approximation by superpositions of a sigmoidal function.
\newblock \emph{Mathematics of Control, Signals, and Systems}, 2:\penalty0 303--314, 1989.

\bibitem[Delbaen and Schachermayer(1994)]{delbaen94general}
F.~Delbaen and W.~Schachermayer.
\newblock A general version of the fundamental theorem of asset pricing.
\newblock \emph{Mathematische Annalen}, 300:\penalty0 463--520, 1994.

\bibitem[Delbaen and Schachermayer(1995)]{delbaen95absolutely}
F.~Delbaen and W.~Schachermayer.
\newblock The existence of absolutely continuous local martingale measures.
\newblock \emph{The Annals of Applied Probability}, 5:\penalty0 926--945, 1995.

\bibitem[Diggle and Gratton(1984)]{diggle84inference}
P.~J. Diggle and R.~J. Gratton.
\newblock {Monte Carlo} methods of inference for implicit statistical models.
\newblock \emph{Journal of the Royal Statistical Society. Series B (Methodological)}, 46:\penalty0 193--212, 1984.

\bibitem[{\'E}mery(1979)]{emery79topologie}
M.~{\'E}mery.
\newblock Une topologie sur l'espace des semimartingales.
\newblock \emph{S{\'e}minaire de Probabilit{\'e}s}, 13:\penalty0 260--280, 1979.

\bibitem[Filipovi\'{c}(2001)]{filipovic01consistency}
D.~Filipovi\'{c}.
\newblock \emph{Consistency Problems for Heath-Jarrow-Morton Interest Rate Models}.
\newblock Springer, 2001.

\bibitem[Fissler and Ziegel(2016)]{fissler16higher}
T.~Fissler and J.~F. Ziegel.
\newblock Higher order elicitability and {Osband}'s principle.
\newblock \emph{The Annals of Statistics}, 44:\penalty0 1680--1707, 2016.

\bibitem[Gierjatowicz et~al.(2022)Gierjatowicz, Sabate-Vidales, {\v{S}}i{\v{s}}ka, Szpruch, and {\v{Z}}uri{\v{c}}]{gierjatowicz22robust}
P.~Gierjatowicz, M.~Sabate-Vidales, D.~{\v{S}}i{\v{s}}ka, {\L}.~Szpruch, and {\v{Z}}.~{\v{Z}}uri{\v{c}}.
\newblock Robust pricing and hedging via neural stochastic differential equations.
\newblock \emph{Journal of Computational Finance}, 26\penalty0 (3):\penalty0 1--32, 2022.

\bibitem[Goodfellow et~al.(2014)Goodfellow, Pouget-Abadie, Mirza, Xu, Warde-Farley, Ozair, Courville, and Bengio]{goodfellow14generative}
I.~J. Goodfellow, J.~Pouget-Abadie, M.~Mirza, B.~Xu, D.~Warde-Farley, S.~Ozair, A.~Courville, and Y.~Bengio.
\newblock Generative adversarial nets.
\newblock In \emph{Advances in Neural Information Processing Systems}, volume~27, pages 2672--2680, 2014.

\bibitem[Hardy et~al.(1952)Hardy, Littlewood, and P{\'o}lya]{hardy52inequalities}
G.~H. Hardy, J.~E. Littlewood, and G.~P{\'o}lya.
\newblock \emph{Inequalities}.
\newblock Cambridge University Press, 2nd edition, 1952.

\bibitem[Hornik(1991)]{hornik91approximation}
K.~Hornik.
\newblock Approximation capabilities of multilayer feedforward networks.
\newblock \emph{Neural Networks}, 4:\penalty0 251--257, 1991.

\bibitem[Jacod(1980)]{jacod80integrales}
J.~Jacod.
\newblock Int{\'e}grales stochastiques par rapport {\`a} une semi-martingale vectorielle et changements de filtration.
\newblock \emph{S{\'e}minaire de Probabilit{\'e}s}, 14:\penalty0 161--172, 1980.

\bibitem[Jacod(1985)]{jacod85grossissement}
J.~Jacod.
\newblock Grossissement initial, hypoth{\`e}se ({$H^\prime$}) et th{\'e}or{\`e}me de {Girsanov}.
\newblock In \emph{Grossissements de filtrations: exemples et applications}, pages 15--35. Springer, 1985.

\bibitem[Jeulin and Yor(1978)]{jeulin78grossissement}
T.~Jeulin and M.~Yor.
\newblock Grossissement d'une filtration et semi-martingales: formules explicites.
\newblock \emph{S{\'e}minaire de Probabilit{\'e}s}, 12:\penalty0 78--97, 1978.

\bibitem[Kallenberg(2021)]{kallenberg21foundations}
O.~Kallenberg.
\newblock \emph{Foundations of Modern Probability}.
\newblock Springer, 3rd edition, 2021.

\bibitem[Kardaras(2013)]{kardaras13closure}
C.~Kardaras.
\newblock On the closure in the {Emery} topology of semimartingale wealth-process sets.
\newblock \emph{The Annals of Applied Probability}, 23:\penalty0 1355--1376, 2013.

\bibitem[Kawamura(2011)]{kawamura11singular}
K.~Kawamura.
\newblock On the set of points where {Lebesgue's} singular function has the derivative zero.
\newblock \emph{Proceedings of the Japan Academy, Series A, Mathematical Sciences}, 87:\penalty0 162--166, 2011.

\bibitem[Kidger et~al.(2021)Kidger, Foster, Li, Oberhauser, and Lyons]{kidger21neural}
P.~Kidger, J.~Foster, X.~Li, H.~Oberhauser, and T.~Lyons.
\newblock Neural {SDEs} as infinite-dimensional {GANs}.
\newblock In \emph{Proceedings of the 38th International Conference on Machine Learning}, pages 5453--5463, 2021.

\bibitem[Kiefer and Wolfowitz(1952)]{kiefer52stochastic}
J.~Kiefer and J.~Wolfowitz.
\newblock Stochastic estimation of the maximum of a regression function.
\newblock \emph{The Annals of Mathematical Statistics}, 23:\penalty0 462--466, 1952.

\bibitem[Kingma and Ba(2015)]{kingma15adam}
D.~P. Kingma and J.~L. Ba.
\newblock {Adam}: {A} method for stochastic optimization.
\newblock In \emph{Proceedings of the 3rd International Conference on Learning Representations}, 2015.

\bibitem[Kruglov(2010)]{kruglov10continuity}
V.~M. Kruglov.
\newblock On the continuity of natural filtrations of processes with independent increments.
\newblock \emph{Theory of Probability \& Its Applications}, 54:\penalty0 693--699, 2010.

\bibitem[Kurtz(2014)]{kurtz14weak}
T.~G. Kurtz.
\newblock Weak and strong solutions of general stochastic models.
\newblock \emph{Electronic Communications in Probability}, 19\penalty0 (58):\penalty0 1--16, 2014.

\bibitem[Liao et~al.(2024)Liao, Ni, Sabate-Vidales, Szpruch, Wiese, and Xiao]{liao24signature}
S.~Liao, H.~Ni, M.~Sabate-Vidales, L.~Szpruch, M.~Wiese, and B.~Xiao.
\newblock {Sig-Wasserstein GANs} for conditional time series generation.
\newblock \emph{Mathematical Finance}, 34:\penalty0 622--670, 2024.

\bibitem[M{\'e}min(1980)]{memin80espaces}
J.~M{\'e}min.
\newblock Espaces de semi martingales et changement de probabilit{\'e}.
\newblock \emph{Zeitschrift f{\"u}r Wahrscheinlichkeitstheorie und Verwandte Gebiete}, 52:\penalty0 9--39, 1980.

\bibitem[Minkowski(1905)]{minkowski05geometrie}
H.~Minkowski.
\newblock Zur {Geometrie} der {Zahlen}.
\newblock In \emph{Verhandlungen des dritten Internationalen Mathematiker-Kongresses in Heidelberg vom 8. bis 13. August 1904}, pages 164--173. B. G. Teubner, 1905.

\bibitem[M{\"u}ller(1997)]{muller97integral}
A.~M{\"u}ller.
\newblock Integral probability metrics and their generating classes of functions.
\newblock \emph{Advances in Applied Probability}, 29:\penalty0 429--443, 1997.

\bibitem[Nguyen et~al.(2010)Nguyen, Wainwright, and Jordan]{nguyen10estimating}
X.~Nguyen, M.~J. Wainwright, and M.~I. Jordan.
\newblock Estimating divergence functionals and the likelihood ratio by convex risk minimization.
\newblock \emph{IEEE Transactions on Information Theory}, 56:\penalty0 5847--5861, 2010.

\bibitem[Nowozin et~al.(2016)Nowozin, Cseke, and Tomioka]{nowozin16variational}
S.~Nowozin, B.~Cseke, and R.~Tomioka.
\newblock $f$-{GAN}: {Training} generative neural samplers using variational divergence minimization.
\newblock In \emph{Advances in Neural Information Processing Systems}, volume~29, pages 271--279, 2016.

\bibitem[Pflug and Pichler(2012)]{pflug12distance}
G.~C. Pflug and A.~Pichler.
\newblock A distance for multistage stochastic optimization models.
\newblock \emph{SIAM Journal on Optimization}, 22:\penalty0 1--23, 2012.

\bibitem[Picard(2011)]{picard11representation}
J.~Picard.
\newblock Representation formulae for the fractional {Brownian} motion.
\newblock In \emph{S{\'e}minaire de Probabilit{\'e}s {XLIII}}, pages 3--70. Springer, 2011.

\bibitem[Revuz and Yor(1999)]{revuz99continuous}
D.~Revuz and M.~Yor.
\newblock \emph{Continuous Martingales and Brownian Motion}.
\newblock Springer, 3rd edition, 1999.

\bibitem[Robbins and Monro(1951)]{robbins51stochastic}
H.~Robbins and S.~Monro.
\newblock A stochastic approximation method.
\newblock \emph{The Annals of Mathematical Statistics}, 22:\penalty0 400--407, 1951.

\bibitem[Rudin(1976)]{rudin76principles}
W.~Rudin.
\newblock \emph{Principles of Mathematical Analysis}.
\newblock McGraw-Hill, 3rd edition, 1976.

\bibitem[Salem(1943)]{salem43singular}
R.~Salem.
\newblock On some singular monotonic functions which are strictly increasing.
\newblock \emph{Transactions of the American Mathematical Society}, 53:\penalty0 427--439, 1943.

\bibitem[Sriperumbudur et~al.(2012)Sriperumbudur, Fukumizu, Gretton, Sch{\"o}lkopf, and Lanckriet]{sriperumbudur12empirical}
B.~K. Sriperumbudur, K.~Fukumizu, A.~Gretton, B.~Sch{\"o}lkopf, and G.~R.~G. Lanckriet.
\newblock On the empirical estimation of integral probability metrics.
\newblock \emph{Electronic Journal of Statistics}, 6:\penalty0 1550--1599, 2012.

\bibitem[Stricker(1981)]{stricker81remarques}
C.~Stricker.
\newblock Quelques remarques sur la topologie des semimartingales. {Applications} aux int{\'e}grales stochastiques.
\newblock \emph{S{\'e}minaire de Probabilit{\'e}s}, 15:\penalty0 499--522, 1981.

\bibitem[Szarek(1976)]{szarek76best}
S.~Szarek.
\newblock On the best constants in the {Khinchin} inequality.
\newblock \emph{Studia Mathematica}, 58:\penalty0 197--208, 1976.

\bibitem[Villani(2009)]{villani09optimal}
C.~Villani.
\newblock \emph{Optimal Transport: Old and New}.
\newblock Springer, 2009.

\bibitem[Wiese et~al.(2020)Wiese, Knobloch, Korn, and Kretschmer]{wiese20quant}
M.~Wiese, R.~Knobloch, R.~Korn, and P.~Kretschmer.
\newblock Quant {GANs}: {Deep} generation of financial time series.
\newblock \emph{Quantitative Finance}, 20:\penalty0 1419--1440, 2020.

\bibitem[Xu et~al.(2020)Xu, Wenliang, Munn, and Acciaio]{xu20causal}
T.~Xu, L.~K. Wenliang, M.~Munn, and B.~Acciaio.
\newblock {COT-GAN}: {Generating} sequential data via causal optimal transport.
\newblock In \emph{Advances in Neural Information Processing Systems}, volume~33, pages 8798--8809, 2020.

\end{thebibliography}

\appendix

\section{Auxiliary results}\label{sec:auxiliary}

\begin{proof}[Proof of Lemma~\ref{lem:elementary-approximation}]
Let $H\in\mathcal E$ with $\|H\|_\infty\leq b$ be represented as in~\eqref{eq:elementary} with times $0=t_0<\cdots<t_m=1$ and coefficients $\eta,\xi_0,\ldots,\xi_{m-1}$, and denote the $L^p(\PP)$-norm by $\|\cdot\|_p$, $p=1,2$.
There exist rational partitions $0=r_{0,n}<\cdots<r_{m,n}=1$ such that $r_{i,n}\searrow t_i$ for every $i$ as $n\to\infty$.
Since $\mathcal F_{t_i}\subseteq\mathcal F_{r_{i,n}}$, there exist $\eta_n\in\mathcal A_0$ and $\xi_{i,n}\in\mathcal A_{r_{i,n}}$ satisfying $\|\eta_n-\eta\|_2+\sum_{i=0}^{m-1}\|\xi_{i,n}-\xi_i\|_2\leq2^{-n}$.
If $\eta=0$ and $0\in\mathcal A_0$, we may choose $\eta_n=0$ for every $n\in\mathbb N$.
We denote the elementary predictable process with partition times $r_{i,n}$ and coefficients $\eta_n,\xi_{0,n},\ldots,\xi_{m-1,n}$ by $H^n$, and put $a_n=|\eta_n-\eta|+\sum_{i=0}^{m-1}|\xi_{i,n}-\xi_i|$.
Using monotone convergence and the fact that $\|\cdot\|_1\leq\|\cdot\|_2$, we have $\mathbb E[\sum_{n\geq1}a_n]=\sum_{n\geq1}\mathbb E[a_n]\leq\sum_{n\geq1}2^{-n}<\infty$.
Hence $\sum_{n\geq1}a_n<\infty$ almost surely, and thus $a_n\to0$ almost surely.

Let $M>\|H\|_\infty$ and, for any real-valued c\`adl\`ag process $Z$ and $1\leq i<m$, set $\rho_{i,n}=\sup_{s\in[t_i,r_{i,n}]}|Z_s-Z_{t_i}|$.
Since the paths of $Z$ are c\`adl\`ag, we have $\rho_{i,n}\to0$ and $Z_1^*<\infty$ almost surely.
Adding and subtracting the elementary integral with partition times $r_{i,n}$ and the original coefficients, we obtain from~\eqref{eq:elementary-integral}, for every $t\in[0,1]$,
\begin{align*}
((H^n-H)\cdot Z)_t
&=(\eta_n-\eta)Z_0
+\sum_{i=0}^{m-1}(\xi_{i,n}-\xi_i)
\bigl(Z_{t\wedge r_{i+1,n}}-Z_{t\wedge r_{i,n}}\bigr)\\
&\quad+\sum_{i=1}^{m-1}(\xi_{i-1}-\xi_i)
\bigl(Z_{t\wedge r_{i,n}}-Z_{t\wedge t_i}\bigr).
\end{align*}
Taking absolute values and the supremum over $t\in[0,1]$, we obtain
\begin{equation*}
\begin{aligned}
\bigl((H^n-H)\cdot Z\bigr)_1^*
&\leq 2Z_1^*a_n+\sum_{i=1}^{m-1}|\xi_{i-1}-\xi_i|\rho_{i,n}\\
&\leq 2Z_1^*a_n+2M\sum_{i=1}^{m-1}\rho_{i,n}
\rightarrow0\qquad\mathbb P\text{-almost surely}.
\end{aligned}
\end{equation*}

Suppose now that $Z\in\mathcal S$.
Since $r_{i,n}\searrow t_i$ for every $i$ and $a_n\to0$ almost surely, we have $H_t^n\to H_t$ for every $t\in[0,1]$ outside a common null set.
The uniformly bounded sequence of elementary predictable processes $\widetilde H^n=(-M)\vee(H^n\wedge M)$ therefore also converges pointwise to $H$ outside this null set, and \citet[Proposition~3]{emery79topologie} yields $\widetilde H^n\cdot Z\to H\cdot Z$ in $\mathcal T_{\mathrm E}$.
Moreover, since $(H^n)_1^*\leq\|H\|_\infty+a_n$ almost surely, we have $\mathbb P((H^n)_1^*>M)\to0$.
On the event $\{(H^n)_1^*\leq M\}$, the elementary integrals $H^n\cdot Z$ and $\widetilde H^n\cdot Z$ coincide on $[0,1]$, and hence so do $K\cdot(H^n\cdot Z)$ and $K\cdot(\widetilde H^n\cdot Z)$ for every $K\in\mathcal E_1$.
Hence, by~\eqref{eq:emery},
\begin{equation*}
d_{\mathrm E}(H^n\cdot Z,\widetilde H^n\cdot Z)=\sup_{K\in\mathcal E_1}\mathbb E\bigl[1\wedge(K\cdot((H^n-\widetilde H^n)\cdot Z))_1^*\mathbf1_{\{(H^n)_1^*>M\}}\bigr]\leq\mathbb P((H^n)_1^*>M)\rightarrow0.
\end{equation*}
An application of the triangle inequality yields the second assertion.
\end{proof}

\begin{proof}[Proof of Lemma~\ref{lem:conditional-representatives}]
For each $r\in D$, choose a version $z_r=f_r(C,\cdot)$ of $Z_r$ using the factorization following Theorem~\ref{thm:disintegration}.
We first identify a $\mathcal G_1^0$-measurable event of probability one on which the map $r\mapsto z_r$ admits a c\`adl\`ag extension to $[0,1]$.
Let $A$ be the event on which the following two conditions hold:
\begin{itemize}
\item For each $k\in\mathbb N$, there is a finite upper bound on the number of pairwise disjoint intervals $[u_i,v_i]$ with endpoints in $D$ and $|z_{v_i}-z_{u_i}|>1/k$.
\item For each $r\in D\setminus\{1\}$, $z_{r_n}\to z_r$ along a fixed sequence $r_n\in D\cap(r,1]$ decreasing to $r$.
\end{itemize}
For fixed $k,m\in\mathbb N$, let $A_{k,m}$ be the event that there exist at least $m$ pairwise disjoint intervals $[u_i,v_i]$ with endpoints in $D$ and $|z_{v_i}-z_{u_i}|>1/k$ for $i=1,\ldots,m$.
Since $D$ is countable and $z_r$ is $\mathcal G_1^0$-measurable for every $r\in D$, we have $A_{k,m}\in\mathcal G_1^0$.
The event on which the first condition holds is therefore $\mathcal G_1^0$-measurable, as it can be written as $\bigcap_{k=1}^{\infty}\bigcup_{m=1}^{\infty}A_{k,m}^{\mathrm c}$.
For each $r\in D\setminus\{1\}$, the event $\{z_{r_n}\to z_r\}$ is also $\mathcal G_1^0$-measurable since $z_r$ and $z_{r_n}$, $n\in\mathbb N$, are $\mathcal G_1^0$-measurable, and
\begin{equation*}
\{z_{r_n}\to z_r\}=\bigcap_{k=1}^{\infty}\bigcup_{N=1}^{\infty}\bigcap_{n=N}^{\infty}\left\{|z_{r_n}-z_r|<1/k\right\}.
\end{equation*}
Since $D$ is countable, the event on which the second condition holds therefore also belongs to $\mathcal G_1^0$.
Hence $A\in\mathcal G_1^0$.

To see that $\mathbb P(A)=1$, note that, on an event of probability one, $z_r=Z_r$ for every $r\in D$ and $Z$ has c\`adl\`ag paths.
Since every c\`adl\`ag function on $[0,1]$ can be uniformly approximated by c\`adl\`ag step functions, for each such path $Z(\omega)$ and each $k\in\mathbb N$, there is a c\`adl\`ag step function $s$ satisfying
\begin{equation*}
\sup_{t\in[0,1]}|Z_t(\omega)-s(t)|<\frac{1}{3k}.
\end{equation*}
For every interval $[u,v]$ on which $|Z_v(\omega)-Z_u(\omega)|>1/k$, we then have $|s(v)-s(u)|>1/(3k)$.
Since $s(u)\neq s(v)$, the function $s$ has at least one jump in $(u,v]$.
As the intervals $[u_i,v_i]$ are pairwise disjoint and $s$ has only finitely many jumps on $[0,1]$, their number is bounded by the number of jumps of $s$, which establishes the first condition.
The right-continuity of $Z$ implies that $z_{r_n}=Z_{r_n}\to Z_r=z_r$ for every $r\in D\setminus\{1\}$, establishing the second condition.
Hence $\mathbb P(A)=1$.

On $A$, the limits $\lim_{D\ni r\downarrow t}z_r$ and $\lim_{D\ni r\uparrow t}z_r$ exist and are finite for every $t\in[0,1)$ and $t\in(0,1]$, respectively.
Indeed, if any of those one-sided limits failed to exist or were not finite, then there would exist $k\in\mathbb N$ such that every one-sided neighborhood of $t$ on the corresponding side contains points $u,v\in D$ with $u<v$ and $|z_v-z_u|>1/k$.
By choosing each subsequent interval strictly between $t$ and the preceding interval, we could construct arbitrarily many pairwise disjoint intervals $[u_i, v_i]$ with $|z_{v_i}-z_{u_i}|>1/k$, contradicting the first condition defining $A$.

On $A$, we can thus define
\begin{equation*}
\widetilde Z_t=\lim_{\substack{r\downarrow t\\r\in D}}z_r,\quad t\in[0,1),\qquad \widetilde Z_1=z_1.
\end{equation*}
To establish the right-continuity of $\widetilde Z$ on $A$, fix $t\in[0,1)$ and $\varepsilon>0$.
Since $\widetilde Z_t=\lim_{D\ni r\downarrow t}z_r$, there exists $\delta\in(0,1-t)$ such that $|z_r-\widetilde Z_t|<\varepsilon/2$ for every $r\in D\cap(t,t+\delta)$.
For every $s\in(t,t+\delta)$, taking the limit as $D\ni r\downarrow s$ yields $|\widetilde Z_s-\widetilde Z_t|\leq\varepsilon/2$.
Similarly, for $t\in(0,1]$, let $l=\lim_{D\ni r\uparrow t}z_r$ and choose $\delta\in(0,t)$ such that $|z_r-l|<\varepsilon/2$ for every $r\in D\cap(t-\delta,t)$.
For every $s\in(t-\delta,t)$, taking the limit as $D\ni r\downarrow s$ yields $|\widetilde Z_s-l|\leq\varepsilon/2$.
Hence $\widetilde Z$ has c\`adl\`ag paths on $A$.

On $A$, the second condition defining $A$ implies that $\widetilde Z_r=z_r$ for every $r\in D\setminus\{1\}$, and $\widetilde Z_1=z_1$ holds by definition.
Set $\widetilde Z_t=0$ on $A^{\mathrm c}$ for every $t\in[0,1]$.
To see that $\widetilde Z_t$ is $\mathcal G_1^0$-measurable for every $t\in[0,1]$, choose, for each $t\in[0,1)$, a deterministic sequence $(r_n)_{n\in\mathbb N}$ in $D\cap(t,1]$ decreasing to $t$.
Since
\begin{equation*}
\widetilde Z_t=\lim_{n\to\infty}\mathbf1_Az_{r_n},\quad t\in[0,1),\qquad \widetilde Z_1=\mathbf1_Az_1,
\end{equation*}
and since $A\in\mathcal G_1^0$ and $z_r$ is $\mathcal G_1^0$-measurable for every $r\in D$, the assertion follows.
Finally, since $\widetilde Z_r=Z_r$ simultaneously for all $r\in D$ on an event of probability one, the right-continuity of both processes implies that $\widetilde Z$ and $Z$ are indistinguishable under $\mathbb P$.

By the definition of regular conditional probabilities and the tower property,
\begin{equation*}
\int\mathbb P^c(A)\,\mu(\mathrm dc)=\mathbb E[\mathbb P^C(A)]=\mathbb E\bigl[\mathbb E[\mathbf1_A\mid\sigma(C)]\bigr]=\mathbb P(A)=1,
\end{equation*}
so $\mathbb P^c(A)=1$ for $\mu$-almost every $c$.
Fix $c$ such that $\mathbb P^c(A\cap\{C=c\})=1$ and $\mathbb F^c$ is right-continuous.
On $A\cap\{C=c\}$, we then have $\widetilde Z_r=f_r(c,\cdot)$ for every $r\in D$.

Let $N=(A\cap\{C=c\})^{\mathrm c}$.
Since $N$ is a $\mathcal G_1^0$-measurable $\mathbb P^c$-null set, $N^{\mathrm c}$ and all subsets of $N$ belong to $\mathcal F_r^c$ for every $r\in D$.
By the $\mathcal F_r^0$-measurability of $f_r(c,\cdot)$, for every $r\in D$ and $B\in\mathcal B(\mathbb R)$ we have
\begin{equation*}
\{\widetilde Z_r\in B\}=\bigl(\{f_r(c,\cdot)\in B\}\cap N^{\mathrm c}\bigr)\cup\bigl(\{\widetilde Z_r\in B\}\cap N\bigr)\in\mathcal F_r^c.
\end{equation*}
Hence $\widetilde Z_r$ is $\mathcal F_r^c$-measurable for every $r\in D$.
For general $t\in[0,1)$, choose a sequence $(r_n)_{n\in\mathbb N}$ in $D\cap(t,1]$ decreasing to $t$.
Since $\widetilde Z_{r_n}$ is $\mathcal F_{r_m}^c$-measurable for every $n\geq m$, the limit $\widetilde Z_t=\lim_{n\to\infty}\widetilde Z_{r_n}$ is measurable with respect to $\bigcap_{m\in\mathbb N}\mathcal F_{r_m}^c=\mathcal F_t^c$.
Hence $\widetilde Z$ is $\mathbb F^c$-adapted for $\mu$-almost every $c$.

Finally, let $Z'$ and $Z''$ be two c\`adl\`ag processes indistinguishable from $Z$ under $\mathbb P$ such that $Z'_t$ and $Z''_t$ are $\mathcal G_1^0$-measurable for every $t\in[0,1]$.
By right-continuity,
\begin{equation*}
\{Z'_t\neq Z''_t\text{ for some }t\in[0,1]\}
=\bigcup_{r\in D}\{Z'_r\neq Z''_r\}.
\end{equation*}
This event belongs to $\mathcal G_1^0$ and has $\mathbb P$-probability zero.
By disintegration, it has $\mathbb P^c$-probability zero for $\mu$-almost every $c$.
Thus $Z'$ and $Z''$ are indistinguishable under $\mathbb P^c$ for $\mu$-almost every $c$.
\end{proof}

\begin{proof}[Proof of~\Cref{cor:disintegration}]
Let $D$, $\mathcal G_t^0$ and $\mathcal B_r$, $r\in D$, be as in the proof of Theorem~\ref{thm:disintegration}.
Enumerate as $(\xi_j,V_j)_{j\in\mathbb N}$ all pairs $(\xi,V)$ with $\xi\in\mathcal B_0$ and $V$ of the form~\eqref{eq:elementary} with $\eta=0$, $t_i\in D$ and coefficients in $\mathcal B_{t_i}^m$.
By Lemma~\ref{lem:conditional-representatives}, applied to $X$ and each component of $Y$, we may assume that $X_t$ and $Y_t$ are $\mathcal G_1^0$-measurable for every $t\in[0,1]$ and that $X$ and $Y$ are $\mathbb F^c$-adapted for $\mu$-almost every $c$.
For each such $c$, we write $X^c$ and $Y^c$ for these processes under $(\mathbb P^c,\mathbb F^c)$.
As shown in the proof of Theorem~\ref{thm:disintegration}, these processes are semimartingales under $(\mathbb P^c,\mathbb F^c)$ for $\mu$-almost every $c$.
Since $\xi_j$ is $\mathcal F_0^0$-measurable and $V_j$ is elementary $\mathbb F^0$-predictable, we have $G_j\coloneqq\xi_j+V_j\cdot Y\in\mathcal I^{\mathbb G}(Y)$.
By~\eqref{eq:elementary-integral}, $(G_j)_t$ is $\mathcal G_1^0$-measurable for every $t\in[0,1]$.
For each $c$ for which $Y^c$ is a semimartingale, we write $G_j^c$ for the process $G_j$ under $(\mathbb P^c,\mathbb F^c)$.
Since $\mathcal F_t^0\subseteq\mathcal F_t^c$ for every $t\in[0,1]$, the same elementary representation yields $G_j^c\in\mathcal I^c(Y^c)$.

Fix $c$ such that $X^c$ and $Y^c$ are semimartingales and $\mathbb F^c$ is right-continuous.
By Theorem~\ref{thm:density-best-approximation} applied under $(\mathbb P^c,\mathbb F^c)$, $\mathcal G(Y^c,\psi)$ is dense in $\mathcal I^c(Y^c)$.
Fix a generator $\xi+V\cdot Y^c$ in this class, taking $V_0=0$.
Since $\psi$ is bounded, so are $\xi$ and $V$.
We apply Lemma~\ref{lem:elementary-approximation} with $b=\infty$ and the coefficient families $\mathcal B_r$ under $(\mathbb P^c,\mathbb F^c)$ to each component of $V$.
Note that $0\in\mathcal B_0$, so the approximating processes may be chosen to have zero initial value, as noted in the proof of Lemma~\ref{lem:elementary-approximation}.
Since $\mathcal B_s\subseteq\mathcal B_r$ whenever $s\leq r$, we may represent the approximating processes on common refinements of their rational partitions, yielding a sequence $(V^n)_{n\in\mathbb N}$ in $\{V_j:j\in\mathbb N\}$ such that $V^n\cdot Y^c\to V\cdot Y^c$ in the semimartingale topology.
By density of $\mathcal B_0$ in $L^2(\mathcal F_0^c,\mathbb P^c)$, we may also choose a sequence $(\eta_n)_{n\in\mathbb N}$ in $\mathcal B_0$ such that $\|\eta_n-\xi\|_{L^2(\mathbb P^c)}\to0$.
Identifying $\eta_n$ and $\xi$ with constant processes, we have $d_{\mathrm E}^c(\eta_n,\xi)=\mathbb E^c[1\wedge|\eta_n-\xi|]\leq\|\eta_n-\xi\|_{L^1(\mathbb P^c)}\leq\|\eta_n-\xi\|_{L^2(\mathbb P^c)}\to0$.
By continuity of addition, $\eta_n+V^n\cdot Y^c\to\xi+V\cdot Y^c$ in the semimartingale topology.
Since each $\eta_n+V^n\cdot Y^c$ belongs to $\{G_j^c:j\in\mathbb N\}$, this family is dense in $\mathcal I^c(Y^c)$.

Let $(K_k)_{k\in\mathbb N}$ and $\Phi$ be as in the proof of Theorem~\ref{thm:disintegration}, and put $e_j(c)\coloneqq\sup_{k\in\mathbb N}\mathbb E^c[\Phi(K_k\cdot(X-G_j))]$.
Each $e_j$ is Borel-measurable, and by \eqref{eq-disintegration-countable} and the definition of $d^c$, we have $e_j(c)=d^c(X^c,G_j^c)$ for $\mu$-almost every $c$.
Since $\mathbb N$ is countable, these equalities hold simultaneously for all $j\in\mathbb N$ outside a common $\mu$-null set.
By density of $\{G_j^c:j\in\mathbb N\}$ in $\mathcal I^c(Y^c)$ with respect to $d^c$, we have
\begin{equation}\label{eq-disintegration-value}
v(c)=\inf_{g\in\mathcal I^c(Y^c)}d^c(X^c,g)=\inf_{j\in\mathbb N}d^c(X^c,G_j^c)=\inf_{j\in\mathbb N}e_j(c)
\end{equation}
for $\mu$-almost every $c$.
The function $v$ has a Borel-measurable version as a countable infimum of the Borel-measurable functions $e_j$.

Let $G=\xi+V\cdot Y\in\mathcal G^C(Y,\psi)$ with $V_0=0$.
For each $c$, let $\xi^c$ and $V^c$ be obtained by substituting $c$ for $C$ in the arguments of the neural networks defining $\xi$ and the coefficients of $V$.
Since the remaining arguments of these functions are observations of $O$ up to the corresponding partition times and $\psi$ is bounded, $\xi^c$ is $\mathcal F_0^0$-measurable and $V^c$ is bounded and elementary $\mathbb F^0$-predictable.
By~\eqref{eq:elementary-integral}, $G$ has c\`adl\`ag paths, $G_t$ is $\mathcal G_1^0$-measurable for every $t\in[0,1]$, and $G=\xi^c+V^c\cdot Y^c$ on $\{C=c\}$ whenever $Y^c$ is defined.
Since $\mathcal F_t^0\subseteq\mathcal F_t^c$ for every $t\in[0,1]$ and $Y^c$ is a semimartingale for $\mu$-almost every $c$, we have $\xi^c+V^c\cdot Y^c\in\mathcal I^c(Y^c)$ for $\mu$-almost every $c$.

For $\mu$-almost every $c$, every subset of the $\mathbb P^c$-null set $\{C\neq c\}$ belongs to $\mathcal F_0^c$.
For each such $c$, $G$ is therefore $\mathbb F^c$-adapted and $G^c\in\mathcal I^c(Y^c)$, whence $d^c(X^c,G^c)\geq v(c)$.
Integrating this inequality, taking the infimum over $G\in\mathcal G^C(Y,\psi)$ and invoking Theorem~\ref{thm:disintegration}, we obtain
\begin{equation*}
\inf_{G\in\mathcal G^C(Y,\psi)}d^{\mathbb G}(X,G)
=\inf_{G\in\mathcal G^C(Y,\psi)}\int d^c(X^c,G^c)\,\mu(\mathrm dc)
\geq\int v(c)\,\mu(\mathrm dc).
\end{equation*}

For the reverse inequality, let $j_n(c)$ be the least index attaining $\min_{1\leq j\leq n}e_j(c)$.
As in the proof of Theorem~\ref{thm:disintegration}, with $a_j$ replaced by $-e_j$, $j_n$ is Borel-measurable.
Set $A_j=\{j_n(C)=j\}$ for $j=1,\ldots,n$.
Since $A_j\in\sigma(C)\subseteq\mathcal G_0$ for every $j$, we obtain from~\eqref{eq:elementary-integral}
\begin{equation*}
\widetilde G_n\coloneqq\sum_{j=1}^n\mathbf1_{A_j}G_j =\sum_{j=1}^n\mathbf1_{A_j}\xi_j +\biggl(\sum_{j=1}^n\mathbf1_{A_j}V_j\biggr)\cdot Y \in\mathcal I^{\mathbb G}(Y).
\end{equation*}
By construction, $\widetilde G_n$ has c\`adl\`ag paths and $(\widetilde G_n)_t$ is $\mathcal G_1^0$-measurable for every $t\in[0,1]$.
For $\mu$-almost every $c$, we have $\widetilde G_n^c=\widetilde G_n=G_{j_n(c)}^c$ up to $\mathbb P^c$-indistinguishability, where the first equality follows from Lemma~\ref{lem:conditional-representatives} and the second from $\mathbb P^c(C=c)=1$.
Consequently, $d^c(X^c,\widetilde G_n^c)=d^c(X^c,G_{j_n(c)}^c)=e_{j_n(c)}(c)=\min_{1\leq j\leq n}e_j(c)$ for $\mu$-almost every $c$.
The functions $\min_{1\leq j\leq n}e_j$ take values in $[0,1]$ and, by \eqref{eq-disintegration-value}, decrease to $v$ $\mu$-almost everywhere.
Theorem~\ref{thm:disintegration} and dominated convergence therefore yield
\begin{equation}\label{eq-disintegration-finite-minima}
d^{\mathbb G}(X,\widetilde G_n)=\int d^c(X^c,\widetilde G_n^c)\,\mu(\mathrm dc)=\int\min_{1\leq j\leq n}e_j(c)\,\mu(\mathrm dc)\searrow\int v(c)\,\mu(\mathrm dc).
\end{equation}

The process $\widehat O_t=(C,O_t)$ has right-continuous paths in the separable real Banach space $\mathbb R\times E$.
Its natural filtration is given by $\sigma(\widehat O_s:0\leq s\leq t)=\sigma(C)\vee\mathcal F_t^0=\mathcal G_t^0$, with $\PP$-completion $\mathbb G$, which is right-continuous by assumption.
Every continuous linear functional on $\mathbb R\times E$ has the form $(u,x)\mapsto\alpha u+\ell(x)$ with $\alpha\in\mathbb R$ and $\ell\in E^*$.
Replacing $O$ by $\widehat O$ in the definition of $\mathcal G(Y,\psi)$ yields generators whose initial values and integrand coefficients are, componentwise, linear combinations of terms $\psi(b+\alpha C+\sum_i\ell_i(O_{s_i}))$.
These processes therefore belong to $\mathcal G^C(Y,\psi)$.
Applying Theorem~\ref{thm:density-best-approximation} with observation process $\widehat O$ and driving semimartingale $Y$, and using Proposition~\ref{prop:equivalent-emery-metrics}, we may choose $G_n^\psi\in\mathcal G^C(Y,\psi)$ such that $d^{\mathbb G}(G_n^\psi,\widetilde G_n)<1/n$.
By the triangle inequality, $d^{\mathbb G}(X,G_n^\psi)\leq d^{\mathbb G}(X,\widetilde G_n)+d^{\mathbb G}(\widetilde G_n,G_n^\psi)$.
Using \eqref{eq-disintegration-finite-minima}, we obtain the reverse inequality
\begin{equation*}
\inf_{G\in\mathcal G^C(Y,\psi)}d^{\mathbb G}(X,G)\leq d^{\mathbb G}(X,\widetilde G_n)+1/n\rightarrow\int v(c)\,\mu(\mathrm dc).\qedhere
\end{equation*}
\end{proof}

\end{document}